\documentclass[11pt,a4paper]{amsart}
\usepackage[utf8]{inputenc}
\usepackage[T1]{fontenc}
\usepackage{lmodern}
\usepackage[margin=2.5cm]{geometry}
\usepackage{amsmath,amssymb,amsthm}

\newtheorem{theorem}{Theorem}[section]
\newtheorem{proposition}[theorem]{Proposition}
\newtheorem{lemma}[theorem]{Lemma}
\newtheorem{corollary}[theorem]{Corollary}
\theoremstyle{remark}
\newtheorem{remark}[theorem]{Remark}
\newtheorem{example}[theorem]{Example}

\makeatletter
\@namedef{subjclassname@2020}{\textup{2020} Mathematics Subject Classification}
\makeatother

\DeclareMathOperator{\re}{Re}
\DeclareMathOperator{\im}{Im}
\DeclareMathOperator{\rg}{rg}
\newcommand{\C}{\mathbb{C}}
\newcommand{\R}{\mathbb{R}}
\newcommand{\N}{\mathbb{N}}
\newcommand{\D}{\mathbb{D}}
\newcommand{\ip}[2]{\langle #1,#2\rangle}
\newcommand{\cL}{\mathcal{L}}
\title[Lower bounds for contraction semigroups]{Uniform Lower Bounds for $\lambda-A$ Do Not Imply Uniform Lower Bounds for Contraction Semigroups}
\author{Zoran Misajleski}
\address{Faculty of Civil Engineering, Ss.~Cyril and Methodius University in Skopje, Skopje, North Macedonia}
\email{misajleski@gf.ukim.edu.mk}

\author{Riste \v{S}krekovski}
\address{Faculty of Mathematics and Physics, University of Ljubljana, Jadranska 21, 1000 Ljubljana, Slovenia; and Faculty of Information Studies, University of Novo Mesto, Ljubljanska 31a, 8000 Novo Mesto, Slovenia}
\email{riste.skrekovski@fmf.uni-lj.si}

\author{Daniel Velinov}
\address{Faculty of Civil Engineering, Ss.~Cyril and Methodius University in Skopje, Skopje, North Macedonia}
\email{velinovd@gf.ukim.edu.mk}


\begin{document}

\begin{abstract}
Let $T$ be a $C_0$-semigroup of contractions on a Hilbert space with generator $A$. A uniform lower
bound $\|T(t)x\|\ge c_1\|x\|$ implies $\|(\lambda-A)x\|\ge c_2|\re\lambda|\,\|x\|$ on the open left
half-plane. Whether the converse holds was asked by Jacob and Zwart in 2003 (Problem~26 in
arXiv:2410.00416); it does not. We show that for every $\alpha>0$ an explicit
weighted right shift on $L^2(0,\infty)$ is a strongly stable contraction semigroup satisfying the
resolvent bound with optimal constant $c_2=2\sqrt{1+\alpha}/(2+\alpha)$, and that the right shift on
$L^2((0,\infty),w\,ds)$ with nonincreasing $w$, also with operator-valued $w$, satisfies it if and only
if $w$ is doubling. For bounded semigroups the resolvent bound is equivalent to
$\|T(t)x\|\ge K(s/t)^{\beta}\|T(s)x\|$ for $0<s\le t$, with $\beta=O(c_2^{-2})$ for contractions, which
is the correct order; in particular no nonzero orbit decays faster than polynomially. A polynomial bound
uniform in $x$ can fail, even when the range of $\lambda-A$ has codimension one. In discrete time, an explicit
weighted shift $V$ on $\ell^2$ with $V^nx\to0$ for every $x$ satisfies $\|(z-V)x\|\ge c(1-|z|)\|x\|$ on
the unit disc; it is unitarily equivalent to the cogenerator of the right shift on
$L^2((0,\infty),s^{-\alpha}ds)$.
\end{abstract}

\maketitle

\section{Introduction}

Let $T=(T(t))_{t\ge0}$ be a $C_0$-semigroup on a complex Hilbert space $H$ with generator $A$, and
write $\C_-:=\{\lambda\in\C:\re\lambda<0\}$. Consider the two properties
\begin{align}
\|T(t)x\| &\ge c_1\|x\| \qquad (t\ge0,\ x\in H), \label{eq:LB}\\
\|(\lambda-A)x\| &\ge c_2|\re\lambda|\,\|x\| \qquad (\lambda\in\C_-,\ x\in D(A)), \label{eq:RLB}
\end{align}
for some constants $c_1,c_2>0$. Property \eqref{eq:LB} (uniform left-invertibility of the semigroup)
appears naturally in control theory, e.g.\ in connection with exact observability and the Weiss
conjecture, and for bounded semigroups it is equivalent to similarity to an isometric semigroup
(this goes back to Sz.-Nagy \cite{SzN}; see also \cite{OMT,Zwart2013}).

For bounded semigroups, \eqref{eq:LB} implies \eqref{eq:RLB} (see \cite{vN} and \cite[Section 5]{JZ}).
Indeed, for $\lambda=-a+ib\in\C_-$ and $x\in D(A)$ we have
$T(t)x=e^{\lambda t}x-\int_0^te^{\lambda(t-s)}T(s)(\lambda-A)x\,ds$, hence
$c_1\|x\|\le e^{-at}\|x\|+M\|(\lambda-A)x\|/a$ with $M=\sup_t\|T(t)\|$, and $t\to\infty$ gives
\eqref{eq:RLB} with $c_2=c_1/M$. Conversely, if $T$ extends to a group or if $\C_-\subseteq\rho(A)$, then
\eqref{eq:RLB} implies \eqref{eq:LB} for bounded semigroups; see \cite[Section 5]{JZ} and the references
there, in particular \cite{vC1,vC2,Zwart2001}. In \cite[Section 5]{JZ}, Jacob and
Zwart constructed a bounded semigroup (built from an exponentially stable analytic semigroup and an
observation operator which is not exactly observable) satisfying \eqref{eq:RLB} but not
\eqref{eq:LB}; they also showed that \eqref{eq:RLB} with $c_2\ge1$ implies \eqref{eq:LB} for bounded
semigroups \cite[Proposition 5.1]{JZ}.

For \emph{contraction} semigroups the question remained open until recently. It was posed by Jacob and Zwart at a
workshop in Bari in 2003 and is listed as Problem~26 in \cite{OPSO}, with a comment by
C.~Batty (2021) that no answer is known; the comment also refers to a related result on Banach spaces,
proved in \cite[Theorem 5.4, Example 5.6]{BG}. The question is:

\begin{quote}
\emph{Let $T$ be a contraction semigroup on a Hilbert space. Does \eqref{eq:RLB} imply \eqref{eq:LB}?}
\end{quote}
In \cite{OPSO} condition (i) (our \eqref{eq:RLB}) is printed with $m\ge0$ and $x\in H$; it is
presumably intended with $m>0$ and $x\in D(A)$, and this is the version we consider. The comment there
that the implication ``is not true if $T$ is only bounded'' refers to \eqref{eq:RLB}$\Rightarrow$\eqref{eq:LB}
(cf.\ \cite[Section 5]{JZ}).

The answer is negative.

\begin{theorem}\label{thm:main}
Let $\alpha>0$ and define on $H=L^2(0,\infty)$
\[
(T_\alpha(t)g)(s)=\Big(\frac{1+s-t}{1+s}\Big)^{\alpha/2}g(s-t)\ \ (s>t),\quad(T_\alpha(t)g)(s)=0\ \ (0<s\le t).
\]
Then $T_\alpha$ is a $C_0$-semigroup of contractions, $T_\alpha(t)g\to0$ as $t\to\infty$ for every
$g\in H$ (so \eqref{eq:LB} fails), and its generator $A_\alpha$ satisfies \eqref{eq:RLB} with
\[
c_2=c_\alpha:=\frac{2\sqrt{1+\alpha}}{2+\alpha}\in(0,1).
\]
\end{theorem}

Note that $c_\alpha<1$, in accordance with \cite[Proposition 5.1]{JZ}, and that $c_\alpha\to1$ as $\alpha\to0$,
where $T_0$ is the (isometric) right shift.

The case $\alpha=2$ of Theorem~\ref{thm:main}, in the unitarily equivalent form of the right shift on
$L^2((0,\infty),(1+s)^{-2}ds)$ (see Section~\ref{sec:proofmain}) and with the constant $1/\sqrt2$ in \eqref{eq:RLB}, was
obtained earlier by Zampaglione \cite{Zamp} (Zenodo, August 2026), who thereby answered Problem~26 first.
We found Theorem~\ref{thm:main} independently, without knowledge of \cite{Zamp}; it appeared in the first
version of this paper \cite{MSV1}. Theorem~\ref{thm:main} treats all $\alpha>0$ and gives
the optimal constant in \eqref{eq:RLB} (Remark~\ref{rem:sharpness}), which for $\alpha=2$ equals $\sqrt3/2$.

By the results quoted above and the dichotomy of Proposition~\ref{prop:d0}, in any counterexample
$\lambda-A$ is not surjective for any $\lambda\in\C_-$; that is, the \emph{defect}
$\dim H/\rg(\lambda-A)$ is positive. (For completeness, Proposition~\ref{prop:d0} also contains a short
proof of the positive result in the contractive case.) A positive defect alone is not sufficient: the
isometric right shift has defect one and satisfies both \eqref{eq:LB} and \eqref{eq:RLB}. The semigroups
$T_\alpha$ have defect one.

The example is not isolated. For a positive nonincreasing weight $w$, let $B$ be the generator of the
right shift on $L^2((0,\infty),w\,ds)$; for $w=(1+s)^{-\alpha}$ this is, up to unitary equivalence, the
generator of $T_\alpha$. Then $B$ satisfies \eqref{eq:RLB} if and only if $w$ is \emph{doubling}, i.e.\
$\Theta_w:=\sup_{s>0}w(s)/w(2s)<\infty$ (Corollary~\ref{cor:doubling}). For bounded $w$,
\eqref{eq:LB} holds iff $\inf w>0$, so every bounded doubling weight with $w(\infty)=0$ gives a
counterexample, and among right shifts with bounded nonincreasing weights there are no others. The same characterisation holds for weights
$W(s)\in B(\mathcal K)$ which are nonincreasing in the Loewner order, with the doubling condition
$W(s)\le\Theta W(2s)$; the operators $W(s)$ need not commute (Example~\ref{ex:rot}). The optimal constant $c$ in \eqref{eq:RLB}
and the least such $\Theta$ satisfy $\tfrac25\Theta^{-1/2}\le c\le1$ and
$\log\Theta\le640c^{-2}+28c^{-1}$, independently of $\dim\mathcal K$ (Corollary~\ref{cor:char}). For
scalar weights the lower bound improves to $c\ge(e\Theta_w)^{-1/2}$ (Proposition~\ref{prop:scalar}), and
both estimates have the correct order (Proposition~\ref{prop:sharp}).

A doubling weight decays at most polynomially; for instance
$\|T_\alpha(t)g\|\ge(1+t)^{-\alpha/2}\|g\|$. In Section~\ref{sec:orbits} we determine what
\eqref{eq:RLB} implies in general; we say that \eqref{eq:RLB} holds with constant $c$ if it holds with
$c_2=c$. A lower bound $\|T(t)x\|\ge f(t)\|x\|$ with $f$ depending only on $c$ is not possible, because
\eqref{eq:RLB} is invariant under the time change $A\mapsto\nu A$, $\nu>0$, while
$\inf_{\|g\|=1}\|T_\alpha(\nu t)g\|=(1+\nu t)^{-\alpha/2}\to0$ as $\nu\to\infty$. A scale-invariant
lower bound does hold.

\begin{theorem}\label{thm:intro-rel}
Let $T$ be a $C_0$-semigroup on a Hilbert space with $\|T(t)\|\le M$ for all $t\ge0$, and suppose that its
generator satisfies \eqref{eq:RLB} with constant $c$. Then there are $K>0$ and $\beta>0$, depending only
on $M$ and $c$, such that
\begin{equation}\label{eq:rel}
\|T(t)x\|\ \ge\ K\Big(\frac st\Big)^{\beta}\|T(s)x\|\qquad(x\in H,\ 0<s\le t).
\end{equation}
One can take $\beta=482\max\{1,(M/c)^2\}$. Conversely, a bounded $C_0$-semigroup which satisfies
\eqref{eq:rel}, or merely $\|T(2t)x\|\ge\delta\|T(t)x\|$ for all $t>0$ and $x\in H$ with some $\delta>0$,
satisfies \eqref{eq:RLB}.
\end{theorem}

For contraction semigroups the exponent is $O(c^{-2})$, and this order cannot be improved: the
semigroups $T_\alpha$ show that every admissible exponent is at least
$(1+\sqrt{1-c^2})/c^2-1\sim2c^{-2}$ (Remark~\ref{rem:sharp}). Consequently every $T(t)$ is injective,
every nonzero orbit satisfies $\|T(t)x\|\ge k_x(1+t)^{-\beta}$, and the function
\[
m_T(t):=\inf_{\|x\|=1}\|T(t)x\|
\]
either vanishes at every $t>0$ or has a polynomial lower bound (Corollary~\ref{cor:dichotomy}). Both cases
occur, and $T_\alpha$ belongs to the second. The right shift $S$ on
$L^2((0,\infty),s^{-\alpha}ds)$, $\alpha>0$, belongs to the first. It is a strongly stable contraction
semigroup of defect one whose generator satisfies \eqref{eq:RLB} with the same optimal constant
$c_\alpha$ as that of $T_\alpha$, and $m_S(t)=0$ for every $t>0$ (Theorem~\ref{thm:hom}). Since this
constant takes every value in $(0,1)$, neither a constant close to $1$ nor defect one excludes this
behaviour.

There is a discrete analogue. For a contraction $V$ the counterparts of \eqref{eq:LB} and \eqref{eq:RLB}
are the conditions \eqref{eq:LBd} and \eqref{eq:RLBd} of Section~\ref{sec:discrete}, and an explicit
weighted shift on $\ell^2$ satisfies \eqref{eq:RLBd} but not \eqref{eq:LBd}
(Theorem~\ref{thm:discrete}). The two settings are linked by
the cogenerator $V=(A+1)(A-1)^{-1}$ of a contraction semigroup. If the generator satisfies \eqref{eq:RLB}
with constant $c$, then the cogenerator satisfies \eqref{eq:RLBd} with constant $c/(2+2c)$
(Proposition~\ref{prop:cogen}), and the cogenerator of the shift on $L^2((0,\infty),s^{-\alpha}ds)$ is
unitarily equivalent to the weighted shift of Theorem~\ref{thm:discrete}
(Theorem~\ref{thm:cogen-hom}). The constant $c/(2+2c)$ is asymptotically optimal as $c\to0$
(Corollary~\ref{cor:cogen-sharp}).

The proof of Theorem~\ref{thm:intro-rel} uses Plancherel's theorem along an orbit
to show that the function $u\mapsto\|T(u)x\|^2$ satisfies the family of weighted Hardy inequalities
which characterises \eqref{eq:RLB} for the right shift with this weight. The result then follows from
the fact that a nonincreasing
function satisfying this family is doubling (Proposition~\ref{prop:doubling}).

Throughout, $\log$ is the natural logarithm, $c_\alpha$ is the constant of Theorem~\ref{thm:main}, and
$c_{\rm opt}$ denotes the optimal (largest) constant in \eqref{eq:RLB} for the operator under
consideration; since the set of admissible constants is closed, \eqref{eq:RLB} holds with
$c_{\rm opt}$ itself.

\section{Proof of Theorem \ref{thm:main}}\label{sec:proofmain}

Let $w(s)=(1+s)^{-\alpha}$ and let $S$ be the right shift semigroup on $L^2_w:=L^2((0,\infty),w\,ds)$,
$(S(t)h)(s)=h(s-t)\mathbf 1_{(t,\infty)}(s)$. The map $U:L^2_w\to L^2(0,\infty)$,
$Uh=w^{1/2}h$, is unitary, and $T_\alpha(t)=US(t)U^{-1}$. Hence $T_\alpha$ is a $C_0$-semigroup and
\[
\|T_\alpha(t)g\|^2=\int_0^\infty\Big(\frac{1+u}{1+u+t}\Big)^{\alpha}|g(u)|^2\,du .
\]
This shows $\|T_\alpha(t)\|\le1$ and, by dominated convergence, $T_\alpha(t)g\to0$ as $t\to\infty$.
It also shows that $\inf_{\|g\|=1}\|T_\alpha(t)g\|=(1+t)^{-\alpha/2}$ (take $g$ supported near $0$).
The generator of $S$ is $-\frac{d}{ds}$ with domain $\{h\in H^1_{\mathrm{loc}}: h,h'\in L^2_w,\ h(0)=0\}$
(Lemma~\ref{lem:gen});
conjugating with $U$ (multiplication by the smooth function $w^{1/2}$ with bounded logarithmic
derivative) gives
\[
A_\alpha g=-g'+q g,\qquad q(s)=-\frac{\alpha}{2(1+s)},\qquad D(A_\alpha)=H^1_0(0,\infty).
\]

\emph{Claim 1: for $k\in H^1_0(0,\infty)$ and a real-valued function $\psi\in W^{1,\infty}(0,\infty)$,}
\begin{equation}\label{eq:ibp}
\|k'-\psi k\|^2=\|k'\|^2+\int_0^\infty(\psi^2+\psi')|k|^2\,ds .
\end{equation}
Indeed, expanding the square gives
$\|k'-\psi k\|^2=\|k'\|^2-2\re\int_0^\infty\psi k'\bar k\,ds+\int_0^\infty\psi^2|k|^2\,ds$, and since
$2\re(k'\bar k)=(|k|^2)'$,
\[
-2\re\int_0^\infty\psi k'\bar k\,ds=-\int_0^\infty\psi(|k|^2)'\,ds=\int_0^\infty\psi'|k|^2\,ds ,
\]
because $\psi|k|^2$ vanishes at $0$ and at $\infty$ ($k\in H^1_0$).

\emph{Claim 2: $A_\alpha$ satisfies \eqref{eq:RLB} with $c_2=c_\alpha$.}
Let $\lambda=-a+ib$ with $a>0$, $b\in\R$, and $g\in H^1_0(0,\infty)$. Put $k(s)=e^{ibs}g(s)$. Then
$k\in H^1_0$, $\|k\|=\|g\|$ and
\[
e^{ibs}(\lambda-A_\alpha)g=k'-\rho k,\qquad \rho(s):=a-\frac{l}{1+s},\quad l:=\frac\alpha2 .
\]
Hence $\|(\lambda-A_\alpha)g\|=\|k'-\rho k\|$, independently of $b$. Set $x=1+s$ and
\[
\kappa:=\frac{al}{l+1}=\frac{a\alpha}{\alpha+2},\qquad \varphi(s):=\frac{l+1}{x}-\kappa .
\]
(The function $\varphi$ is the logarithmic derivative of $x^{l+1}e^{-\kappa x}$.) A direct computation gives
\[
\rho^2+\rho'=a^2-\frac{2al}{x}+\frac{l(l+1)}{x^2},\qquad
\varphi^2+\varphi'=\kappa^2-\frac{2\kappa(l+1)}{x}+\frac{l(l+1)}{x^2},
\]
so that, since $\kappa(l+1)=al$,
\[
\rho^2+\rho'=\varphi^2+\varphi'+(a^2-\kappa^2).
\]
The functions $\rho$ and $\varphi$ are bounded with bounded derivatives. Applying \eqref{eq:ibp} with
$\psi=\rho$ and with $\psi=\varphi$ we obtain
\begin{align*}
&\|(\lambda-A_\alpha)g\|^2=\|k'-\varphi k\|^2+(a^2-\kappa^2)\|g\|^2\ \\
&\ge\ a^2\Big(1-\frac{\alpha^2}{(\alpha+2)^2}\Big)\|g\|^2
=\frac{4(1+\alpha)}{(2+\alpha)^2}\,a^2\|g\|^2 .
\end{align*}
This is \eqref{eq:RLB} with $c_2=2\sqrt{1+\alpha}/(2+\alpha)$, and the proof is complete. \qed

\begin{remark}[Sharpness]\label{rem:sharpness}
The constant $c_2$ is optimal. Take $k=\chi\,x^{l+1}e^{-\kappa x}$ with a fixed smooth cut-off $\chi$
vanishing near $s=0$ and equal to $1$ for $s\ge1$. Then $\|k'-\varphi k\|=\|\chi'x^{l+1}e^{-\kappa x}\|=O(1)$,
while $\|k\|^2\asymp\kappa^{-(2l+3)}$ as $a\downarrow0$. Hence
$\|(\lambda-A_\alpha)g\|^2/(a^2\|g\|^2)=c_2^2+O(a^{2l+1})$. The constant is approached as
$a\downarrow0$ and is not attained: the ground state $x^{l+1}e^{-\kappa x}$ does not satisfy the boundary
condition at $s=0$.
\end{remark}

The semigroup $T_\alpha$ has defect one. Indeed, let $\lambda\in\C_-$. A function $v\in L^2(0,\infty)$ is
orthogonal to $\rg(\lambda-A_\alpha)$ if and only if $v'=\big(\bar\lambda+\frac{\alpha}{2(1+s)}\big)v$, that is,
$v=Ce^{\bar\lambda s}(1+s)^{\alpha/2}$, and these functions lie in $L^2(0,\infty)$; the range is closed by
\eqref{eq:RLB}. In particular $\C_-\cap\rho(A_\alpha)=\emptyset$.

\section{Two general facts}\label{sec:general}

We record two facts which hold for all contraction semigroups. The first one shows that the constant in
\eqref{eq:RLB} is at most $1$, and gives a form of \eqref{eq:RLB} which does not contain $\lambda$.

\begin{proposition}\label{prop:var}
Let $A$ generate a contraction semigroup on $H\ne\{0\}$ and let $0<c<1$. Then \eqref{eq:RLB} holds with
constant $c$ if and only if
\begin{equation}\label{eq:var}
\big\|Ax-\ip{Ax}{x}x\big\|\ \ge\ \frac{c}{\sqrt{1-c^2}}\,\big|\re\ip{Ax}{x}\big|\qquad(x\in D(A),\ \|x\|=1).
\end{equation}
Moreover, \eqref{eq:RLB} holds with $c=1$ if and only if the semigroup is isometric, and it never holds
with $c>1$.
\end{proposition}

\begin{proof}
Let $x\in D(A)$, $\|x\|=1$, $\lambda=-a+ib$ and $p=-\re\ip{Ax}{x}\ge0$. Then
$\|(\lambda-A)x\|^2=a^2-2ap+\|(A-ib)x\|^2$, so \eqref{eq:RLB} says that
$(1-c^2)a^2-2ap+\|(A-ib)x\|^2\ge0$ for all $a>0$ and $b\in\R$. For $c>1$ this fails for large $a$. For
$c=1$ it holds if and only if $p=0$ for all such $x$, that is, if and only if $\|T(t)x\|$ is constant for
every $x$. For $c<1$ it is equivalent to $p^2\le(1-c^2)\min_b\|(A-ib)x\|^2$, and
$\min_b\|(A-ib)x\|^2=\|Ax\|^2-(\im\ip{Ax}{x})^2=\|Ax-\ip{Ax}{x}x\|^2+p^2$.
\end{proof}

For $x\in D(A)\setminus\{0\}$ and $\hat x(t)=T(t)x/\|T(t)x\|$ we have
$\frac{d}{dt}\log\|T(t)x\|=\re\ip{A\hat x(t)}{\hat x(t)}$, and
$\|A\hat x-\ip{A\hat x}{\hat x}\hat x\|$ is the speed of $\hat x(t)$ in projective space. Thus
\eqref{eq:var} says that the logarithmic decay rate of an orbit is at most $\sqrt{1-c^2}/c$ times its
projective speed.

The second fact is the positive result for defect zero. It is known for bounded semigroups (see
\cite[Section 5]{JZ}); for the
reader's convenience we give a short proof in the contractive case. We use the theorem of Gomilko and
Shi--Feng \cite{Gomilko,ShiFeng}: \emph{a closed, densely defined operator $G$ on a Hilbert space with
$\{\re\lambda>0\}\subseteq\rho(G)$ generates a bounded $C_0$-semigroup if and only if
$\sup_{\xi>0}\xi\int_\R\big(\|R(\xi+i\eta,G)x\|^2+\|R(\xi+i\eta,G)^*y\|^2\big)\,d\eta\le C(\|x\|^2+\|y\|^2)$
for all $x,y$.}

\begin{proposition}\label{prop:d0}
Let $T$ be a contraction semigroup on a Hilbert space satisfying \eqref{eq:RLB}. Then either
$\C_-\subseteq\rho(A)$, or $\lambda-A$ is not surjective for any $\lambda\in\C_-$. In the first case
\eqref{eq:LB} holds.
\end{proposition}

\begin{proof}
By \eqref{eq:RLB}, $\lambda-A$ is injective for $\lambda\in\C_-$, so $U:=\C_-\cap\rho(A)$ is the set of
$\lambda\in\C_-$ for which $\lambda-A$ is surjective. $U$ is open. If $\lambda_n\in U$ and
$\lambda_n\to\lambda\in\C_-$, then $\|R(\lambda_n,A)\|\le1/(c_2|\re\lambda_n|)$ stays bounded, and since
$\operatorname{dist}(\lambda_n,\sigma(A))\ge1/\|R(\lambda_n,A)\|$, also $\lambda\in\rho(A)$. Thus $U$ is closed
in $\C_-$, and $U=\emptyset$ or $U=\C_-$ by connectedness.

Let $U=\C_-$, so $\|R(\lambda,A)\|\le 1/(c_2|\re\lambda|)$ on $\C_-$. For $a>0$, $s\in\R$, the resolvent
identity gives $R(-a+is,A)=R(a+is,A)+2aR(-a+is,A)R(a+is,A)$, hence
$\|R(-a+is,A)x\|\le(1+2/c_2)\|R(a+is,A)x\|$. By Plancherel and contractivity,
$\int_\R\|R(a+is,A)x\|^2ds=2\pi\int_0^\infty e^{-2at}\|T(t)x\|^2dt\le\frac\pi a\|x\|^2$. The same argument
applies to $A^*$, which generates the contraction semigroup $T^*$ and satisfies
$\|R(\lambda,A^*)\|=\|R(\bar\lambda,A)\|$; note $R(\lambda,A)^*=R(\bar\lambda,A^*)$. Since
$R(\xi+i\eta,-A)=-R(-\xi-i\eta,A)$, the operator $G=-A$ satisfies the condition of the theorem quoted above,
so $-A$ generates a bounded semigroup $\widetilde T$. As $A$ and $-A$ both generate bounded semigroups, $T$
extends to a $C_0$-group with $T(t)^{-1}=\widetilde T(t)$ \cite[Proposition II.3.11]{EN}, and
$\|x\|=\|\widetilde T(t)T(t)x\|\le\sup_{r\ge0}\|\widetilde T(r)\|\,\|T(t)x\|$.
\end{proof}

\section{Right shifts with monotone weights}\label{sec:weights}

In this section we determine when the right shift on a weighted $L^2$-space satisfies \eqref{eq:RLB}
and when it satisfies \eqref{eq:LB}. We work directly with operator-valued weights, because the proofs
are the same as for scalar weights; a reader who is interested only in the scalar case may take
$\mathcal K=\C$ throughout.

\subsection{Setting}
Let $\mathcal K$ be a separable complex Hilbert space and let $W:(0,\infty)\to B(\mathcal K)$ satisfy
\begin{equation}\label{eq:standing}
W(s)=W(s)^*,\qquad W(s)\ge W(t)\ \ (0<s\le t),\qquad w_-(s):=\min\sigma(W(s))>0\ \ (s>0).
\end{equation}
Thus $W$ is nonincreasing in the Loewner order and each $W(s)$ is boundedly invertible; $W$ may be
unbounded as $s\to0$. For $x,y\in \mathcal K$ the function $s\mapsto\ip{W(s)x}{y}$ is a linear combination of
monotone functions, hence Borel; expanding in an orthonormal basis of $\mathcal K$ one sees that
$s\mapsto\ip{W(s)h(s)}{h(s)}$ is measurable for every measurable $h:(0,\infty)\to \mathcal K$. We write
$|x|_s=\ip{W(s)x}{x}^{1/2}$, so that $|x|_t\le|x|_s$ for $s\le t$, and
\[
L^2_W=\Big\{h:(0,\infty)\to \mathcal K\ \text{measurable}:\ \|h\|_W^2=\int_0^\infty|h(s)|_s^2\,ds<\infty\Big\}.
\]
On every interval $[r,R]\subset(0,\infty)$ the norm of $L^2_W$ is equivalent to that of $L^2(\mathcal K)$, and on
$(0,R]$ it dominates it. Hence $L^2_W$ is a Hilbert space in which the functions in $L^2(\mathcal K)$ with compact
support in $(0,\infty)$ are dense. Let $(S(t)h)(s)=h(s-t)\mathbf 1_{(t,\infty)}(s)$. For $\mathcal K=\C$ this is the
right shift on $L^2_w=L^2((0,\infty),w\,ds)$ with a positive nonincreasing weight $w$, where
$w(0+)=\infty$ is allowed; for $w=(1+s)^{-\alpha}$ it is, up to the unitary map $U$ of
Section~\ref{sec:proofmain}, the semigroup of Theorem~\ref{thm:main}. We say that $W$ is \emph{doubling} if
$W(s)\le\Theta W(2s)$ for all $s>0$ and some $\Theta<\infty$, and we write $\Theta_W$ for the least such
$\Theta$. For a scalar weight, $\Theta_w=\sup_{s>0}w(s)/w(2s)$.

\begin{lemma}\label{lem:gen}
$S$ is a $C_0$-semigroup of contractions on $L^2_W$ with
\begin{equation}\label{eq:normS}
\|S(t)h\|_W^2=\int_0^\infty|h(u)|_{u+t}^2\,du .
\end{equation}
Its generator is $B=-\frac{d}{ds}$ with domain
$D(B)=\{h\in AC_{\rm loc}([0,\infty);\mathcal K):\ h(0)=0,\ h,h'\in L^2_W\}$.
\end{lemma}

\begin{proof}
Formula \eqref{eq:normS} is a change of variables, and it gives contractivity. If $h$ is continuous with
support in $[r,R]\subset(0,\infty)$, then
$\|S(t)h-h\|_W^2\le\|W(r)\|\int\|h(s-t)-h(s)\|^2ds\to0$; by density, $S$ is strongly continuous. Let $G$
be its generator and $h\in D(G)$. Extend $h$ and $Gh$ by zero to $(-\infty,0)$, obtaining $\tilde h$
and $\widetilde{Gh}$. Since $W\ge w_-(R)I$ on $(0,R]$, the difference quotients
$(\tilde h(\cdot-t)-\tilde h)/t$ converge to $\widetilde{Gh}$ in $L^2((-\infty,R);\mathcal K)$ for every $R$.
Hence $\tilde h'=-\widetilde{Gh}\in L^2_{\rm loc}(\R;\mathcal K)$ in the sense of distributions, so $\tilde h$ is the
indefinite Bochner integral of $-\widetilde{Gh}$; it is continuous and vanishes on $(-\infty,0]$. Thus
$h\in D(B)$ and $Bh=Gh$. (Since $\mathcal K$ has the Radon--Nikodym property, $AC_{\rm loc}([0,\infty);\mathcal K)$ consists
exactly of the indefinite integrals of functions in $L^1_{\rm loc}([0,\infty);\mathcal K)$.) Conversely, for
$\lambda>0$ the operator $\lambda-G$ is surjective and $\lambda-B$ is injective, because $\lambda h+h'=0$
and $h(0)=0$ force $h=0$. Hence $G=B$.
\end{proof}

\begin{lemma}\label{lem:m}
For $u,t>0$ let $\mu(u,t)\in(0,1]$ be the largest number with $W(u+t)\ge\mu(u,t)W(u)$, that is,
$\mu(u,t)=\min\sigma\big(W(u)^{-1/2}W(u+t)W(u)^{-1/2}\big)$. Then, with
$m_S(t)=\inf_{\|h\|_W=1}\|S(t)h\|_W$ as in the Introduction,
$m_S(t)^2=\operatorname*{ess\,inf}_{u>0}\mu(u,t)$.
\end{lemma}

\begin{proof}
Fix $t>0$. \emph{Claim 1: the two descriptions of $\mu(u,t)$ agree, and $\mu(u,t)\in(0,1]$.} For
a real number $\mu$ the inequality $W(u+t)\ge\mu W(u)$ means that $|x|_{u+t}^2\ge\mu|x|_u^2$ for all
$x\in\mathcal K$. Since $W(u)$ is boundedly invertible by \eqref{eq:standing}, every $x$ can be written as
$x=W(u)^{-1/2}y$, and the inequality becomes $\ip{Cy}{y}\ge\mu\|y\|^2$ for all $y\in\mathcal K$, where
$C=W(u)^{-1/2}W(u+t)W(u)^{-1/2}$. As $C$ is bounded and selfadjoint, this holds if and only if
$\mu\le\min\sigma(C)$. Thus the largest admissible $\mu$ is $\min\sigma(C)$, and
\[
\mu(u,t)=\inf_{x\ne0}\frac{|x|_{u+t}^2}{|x|_u^2} .
\]
We have $\mu(u,t)\le1$ because $W(u+t)\le W(u)$, and $\mu(u,t)>0$ because
$W(u+t)\ge w_-(u+t)I\ge w_-(u+t)\|W(u)\|^{-1}W(u)$.

\emph{Claim 2: $\mu(\cdot,t)$ is measurable}, so that its essential infimum is defined. Let $\{x_j\}$
be a countable dense subset of $\mathcal K\setminus\{0\}$ and $\rho_j(u)=|x_j|_{u+t}^2/|x_j|_u^2$. Each
$\rho_j$ is a quotient of two positive monotone functions of $u$, hence Borel. For fixed $u$ the quotient
$x\mapsto|x|_{u+t}^2/|x|_u^2$ is continuous on $\mathcal K\setminus\{0\}$: both quadratic forms are
continuous because $W(u)$ and $W(u+t)$ are bounded, and the denominator is at least $w_-(u)\|x\|^2>0$.
Therefore the infimum over $x\ne0$ equals the infimum over the $x_j$, that is,
$\mu(u,t)=\inf_j\rho_j(u)$, and $\mu(\cdot,t)$ is measurable.

\emph{Claim 3: $m_S(t)^2\ge\operatorname{ess\,inf}_{u>0}\mu(u,t)$.} By \eqref{eq:normS} and the definition
of $\mu$, for every $h\in L^2_W$,
\[
\|S(t)h\|_W^2=\int_0^\infty|h(u)|_{u+t}^2\,du\ \ge\ \int_0^\infty\mu(u,t)|h(u)|_u^2\,du
\ \ge\ \operatorname*{ess\,inf}_{u>0}\mu(u,t)\,\|h\|_W^2 .
\]

\emph{Claim 4: $m_S(t)^2\le\operatorname{ess\,inf}_{u>0}\mu(u,t)$.} Let $\mu_0>\operatorname{ess\,inf}_{u>0}\mu(u,t)$. The set
$\{u:\mu(u,t)<\mu_0\}$ has positive measure, and it is the union of the sets $\{\rho_j<\mu_0\}$, so
$\{\rho_j<\mu_0\}$ has positive measure for some $j$. Since $(0,\infty)$ is a countable union of compact
intervals, there are $[r,R]\subset(0,\infty)$ and a set $E\subseteq\{\rho_j<\mu_0\}\cap[r,R]$ of positive
measure. Let $h=\mathbf 1_Ex_j$. Then $h\in L^2_W$ and $h\ne0$, because
$0<\|h\|_W^2=\int_E|x_j|_u^2\,du\le(R-r)\|W(r)\|\,\|x_j\|^2$. By \eqref{eq:normS},
\[
\|S(t)h\|_W^2=\int_E|x_j|_{u+t}^2\,du=\int_E\rho_j(u)|x_j|_u^2\,du<\mu_0\int_E|x_j|_u^2\,du=\mu_0\|h\|_W^2 ,
\]
where the inequality is strict because $\rho_j<\mu_0$ and $|x_j|_u>0$ on $E$. Hence $m_S(t)^2<\mu_0$.
Since $\mu_0$ was arbitrary, $m_S(t)^2\le\operatorname{ess\,inf}_{u>0}\mu(u,t)$.
\end{proof}

\begin{corollary}\label{cor:LBshift}
$S$ satisfies \eqref{eq:LB} if and only if $\inf_{s>0}w_-(s)>0$ and $\sup_{s>0}\|W(s)\|<\infty$. For a
scalar weight $w$ this means $0<\inf w\le\sup w<\infty$.
\end{corollary}

\begin{proof}
Let $N=\sup_s\|W(s)\|<\infty$ and $\iota=\inf_sw_-(s)>0$. Then $W(u+t)\ge\iota I\ge(\iota/N)W(u)$ for all
$u,t>0$, so $m_S(t)^2\ge\iota/N$ by Lemma~\ref{lem:m}. Conversely, let \eqref{eq:LB} hold with constant
$c_1$; then $c_1\le1$. By Lemma~\ref{lem:m}, for every $t>0$ we have $W(u+t)\ge c_1^2W(u)$ for almost every $u>0$.
For $t=1$ this gives $W(u)\le c_1^{-2}W(u+1)\le c_1^{-2}W(1)$ for almost every $u\in(0,1)$, hence
$\|W(u)\|\le c_1^{-2}\|W(1)\|$ for all $u>0$ by monotonicity. Moreover, since a countable union of null sets is a null set, there is $u_0>0$ such that
$W(u_0+t)\ge c_1^2W(u_0)\ge c_1^2w_-(u_0)I$ for all rational $t>0$. Since $w_-$ is nonincreasing, it
follows that $w_-(s)\ge c_1^2w_-(u_0)$ for all $s>0$.
\end{proof}

\begin{lemma}\label{lem:reformW}
Let $c>0$. The following are equivalent.
\begin{enumerate}
\item $B$ satisfies \eqref{eq:RLB} with constant $c$.
\item $\|h'-ah\|_W\ge ca\|h\|_W$ for all $a>0$ and $h\in D(B)$.
\item $\int_0^\infty e^{2as}|g'(s)|_s^2\,ds\ge c^2a^2\int_0^\infty e^{2as}|g(s)|_s^2\,ds$ for all $a>0$ and
all $g\in AC_{\rm loc}([0,\infty);\mathcal K)$ with $g(0)=0$ for which both integrals are finite.
\end{enumerate}
If these hold, then \eqref{eq:RLB} holds with the same constant for the translated weight
$W(\cdot+\varepsilon)$, for every $\varepsilon>0$.
\end{lemma}

\begin{proof}
\emph{Claim 1: (i)$\Leftrightarrow$(ii).} We remove the imaginary part of $\lambda$. Recall from
Lemma~\ref{lem:gen} that $Bh=-h'$. Let $\lambda=-a+ib$ with $a>0$, $b\in\R$, let $h\in D(B)$, and put
$k(s)=e^{ibs}h(s)$. Then $k$ is locally absolutely continuous, $k(0)=0$, $|k(s)|_s=|h(s)|_s$ and
$k'=e^{ibs}(h'+ibh)$, so that $|k'(s)|_s\le|h'(s)|_s+|b|\,|h(s)|_s$; hence $k\in D(B)$. Moreover
\[
e^{ibs}(\lambda-B)h=e^{ibs}\big(h'-ah+ibh\big)=k'-ak .
\]
Since multiplication by $e^{ibs}$ does not change the norm of $L^2_W$, we get
$\|(\lambda-B)h\|_W=\|k'-ak\|_W$ and $\|h\|_W=\|k\|_W$, while $|\re\lambda|=a$. Thus, if (ii) holds, then
(ii) applied to $k$ gives $\|(\lambda-B)h\|_W\ge ca\|h\|_W$, which is (i). Conversely, (ii) is the case
$b=0$ of (i).

\emph{Claim 2: (ii)$\Leftrightarrow$(iii).} We remove the term $ah$ with an exponential factor. Fix $a>0$
and let $h=e^{as}g$, that is, $g=e^{-as}h$. Then $h\in AC_{\rm loc}([0,\infty);\mathcal K)$ with $h(0)=0$
if and only if $g$ has these properties, and $h'-ah=e^{as}g'$. Consequently
\[
\|h'-ah\|_W^2=\int_0^\infty e^{2as}|g'(s)|_s^2\,ds,\qquad \|h\|_W^2=\int_0^\infty e^{2as}|g(s)|_s^2\,ds .
\]
If $h\in D(B)$, then $h$ and $h'-ah$ belong to $L^2_W$, so both integrals are finite. Conversely, if both
integrals are finite, then $h\in L^2_W$ and $h'=(h'-ah)+ah\in L^2_W$, so $h\in D(B)$. Hence
$g\mapsto e^{as}g$ maps the functions admitted in (iii) onto $D(B)$, and under this correspondence the
inequality in (iii) is the square of the inequality in (ii).

\emph{Claim 3: the assertion on the translated weight.} Let $\varepsilon>0$ and $W_\varepsilon=W(\cdot+\varepsilon)$,
which again satisfies \eqref{eq:standing}, and let $B_\varepsilon$ be the generator of the right shift on
$L^2_{W_\varepsilon}$. For $h\in D(B_\varepsilon)$ define $(Jh)(s)=h(s-\varepsilon)$ for $s>\varepsilon$ and
$(Jh)(s)=0$ for $0\le s\le\varepsilon$. Then
\[
\|Jh\|_W^2=\int_\varepsilon^\infty|h(s-\varepsilon)|_s^2\,ds=\int_0^\infty|h(u)|_{u+\varepsilon}^2\,du=\|h\|_{W_\varepsilon}^2 .
\]
Because $h(0)=0$, the function $Jh$ is locally absolutely continuous on $[0,\infty)$, with $(Jh)(0)=0$ and
$(Jh)'=J(h')$. Therefore $Jh\in D(B)$ and $(Jh)'-aJh=J(h'-ah)$. If (ii) holds for $W$, then
\[
\|h'-ah\|_{W_\varepsilon}=\|(Jh)'-aJh\|_W\ \ge\ ca\|Jh\|_W=ca\|h\|_{W_\varepsilon}\qquad(a>0,\ h\in D(B_\varepsilon)) .
\]
This is (ii) for the weight $W_\varepsilon$, and by the equivalence (i)$\Leftrightarrow$(ii) applied to
$W_\varepsilon$ it gives \eqref{eq:RLB} for $B_\varepsilon$ with constant $c$.
\end{proof}

By (iii), property \eqref{eq:RLB} is a family of weighted Hardy inequalities which must hold uniformly
in $a>0$.

\subsection{The Hardy family and the necessity of doubling}
The family of inequalities in Lemma~\ref{lem:reformW}(iii) will reappear in Section~\ref{sec:orbits}
for functions which are not weights of a shift, so we give it a name.
Let $\cL$ be the set of Lipschitz functions $f:(0,\infty)\to\C$ whose support is a compact subset of
$(0,\infty)$. Let $v:(0,\infty)\to[0,\infty)$ be measurable and bounded on compact subsets of $(0,\infty)$,
and let $d>0$. We say that $v$ satisfies $(H_d)$ if
\begin{equation}\label{eq:H}
d^2a^2\int_0^\infty|f|^2e^{2au}v(u)\,du\ \le\ \int_0^\infty|f'|^2e^{2au}v(u)\,du\qquad(a>0,\ f\in\cL).
\end{equation}
Both sides are linear in $v$, and $(H_d)$ implies $(H_{d'})$ for $d'\le d$. If the right shift on
$L^2((0,\infty),w\,ds)$ satisfies \eqref{eq:RLB} with constant $c$, then $w$ satisfies $(H_c)$; see the
proof of Theorem~\ref{thm:nec}. The following proposition shows that a nonincreasing
function which satisfies $(H_d)$ is doubling, with a doubling constant of the correct order
(Proposition~\ref{prop:sharp}). For $\Lambda\ge1$ we put
\begin{equation}\label{eq:Thetastar}
\Theta_*(\Lambda):=\exp\big(640\Lambda+28\sqrt\Lambda\big),\qquad
\beta_*(\Lambda):=\tfrac12\log_2\Theta_*(\Lambda)=\frac{320\Lambda+14\sqrt\Lambda}{\log2}\le482\,\Lambda .
\end{equation}

\begin{proposition}\label{prop:doubling}
Let $w:(0,\infty)\to[0,\infty)$ be nonincreasing and suppose that $w$ satisfies $(H_d)$ with $0<d\le1$. Put
$\Lambda=d^{-2}$. Then
\[
w(s)\le\Theta_*(\Lambda)\,w(2s)\qquad(s>0).
\]
\end{proposition}

\begin{proof}
For $a>0$ we always put $L=2\sqrt\Lambda/a$. A \emph{block} is a compact interval of length $L$ contained
in $(0,\infty)$. The \emph{mass} of a block $J$, normalised at $p_0>0$, is $\int_Je^{2a(u-p_0)}w(u)\,du$;
changing $p_0$ multiplies all masses by a common factor.

\emph{Claim 1: the mass of a block is at most a quarter of the total mass of its two
neighbours.} Let $J_{-1},J_0,J_1$ be consecutive blocks (each sharing an endpoint with the next), with
masses $b_{-1},b_0,b_1$. Then
\begin{equation}\label{eq:block}
4b_0\le b_{-1}+b_1 .
\end{equation}
Indeed, let $f$ be linear from $0$ to $1$ on $J_{-1}$, equal to $1$ on $J_0$, linear from $1$ to $0$ on
$J_1$, and $0$ elsewhere. Then $f\in\cL$, $\int|f'|^2e^{2a(u-p_0)}w=(b_{-1}+b_1)/L^2$ and
$\int|f|^2e^{2a(u-p_0)}w\ge b_0$, so \eqref{eq:H} gives $d^2a^2L^2b_0\le b_{-1}+b_1$, and $d^2a^2L^2=4$.

Next we show that a descent of the masses at one scale produces a steeper descent at a slightly finer
scale. We call $p>L$ a \emph{descent node} for $(a,L)$ if the mass of $[p-L,p]$ is larger than the
mass of $[p,p+L]$; its \emph{left mass} is the mass of $[p-L,p]$ normalised at $p$. Let
\[
\theta=\tfrac1{20},\qquad\tau=1+\frac{\theta}{2\sqrt\Lambda},\qquad a'=\tau a,\qquad L'=\frac L\tau=\frac{2\sqrt\Lambda}{a'} .
\]
\emph{Claim 2: if $p\ge4L$ is a descent node for $(a,L)$ with left mass $b$, then there is a descent
node $p'\in[p-4L,p]$ for $(a',L')$ with left mass $b'>2b$.}

Normalise at $p$ and let $b_1<b_0=b$, $b_{-1}$, $b_{-2}$ be the masses of $[p,p+L]$, $[p-L,p]$,
$[p-2L,p-L]$, $[p-3L,p-2L]$. By \eqref{eq:block}, $b_{-1}\ge4b_0-b_1>3b$ and
$b_{-2}\ge4b_{-1}-b_0>11b$; we shall only use $b_{-2}>9b$. Now consider the blocks
$[p-(k+1)L',p-kL']$, $k\ge0$, of length $L'$, with the density $e^{2a'(u-p)}w(u)$. Since
$e^{2a'(u-p)}\le e^{2a(u-p)}$ for $u\le p$, the block $[p-L',p]\subseteq[p-L,p]$ has new mass at most $b$.
Since $(a'-a)L=\theta$, we have $e^{2a'(u-p)}\ge e^{-6\theta}e^{2a(u-p)}$ on $[p-3L,p-2L]$, so the new mass of
this interval exceeds $9e^{-6\theta}b$. Its length is $L<2L'$, so it is covered by at most three of the
new blocks, and these lie in $[p-4L,p-L]$; their left endpoints are at least $p-3L-L'>p-4L\ge0$, so
they are compact subsets of $(0,\infty)$ and hence blocks. Hence one of them, say $J$, has new mass greater than
$3e^{-6\theta}b>2b$. Going from $J$ to the right, the new masses cannot be nondecreasing all the way to
$[p-L',p]$. Let $p'$ be the common endpoint of the first adjacent pair with strictly decreasing mass.
The left block of this pair has new mass at least that of $J$, and $p-4L\le p'\le p$; moreover $p'$ is
at least the right endpoint of $J$, so $p'>L'$. Normalising at
$p'$ instead of $p$ multiplies the masses by $e^{2a'(p-p')}\ge1$. Thus $p'$ is a descent node for
$(a',L')$ with left mass $b'>2b$.

\emph{Claim 3: for every $a>0$ there is no descent node $p>4L/(1-\tau^{-1})$ for $(a,L)$}; that is,
descent nodes cannot lie far from the origin. Suppose
that $p_0$ is one, with left mass $b_0$; note that $b_0>0$. Let $\rho=p_0-4L/(1-\tau^{-1})>0$,
$a_j=\tau^ja$ and $L_j=\tau^{-j}L$. Applying Claim~2
repeatedly we obtain descent nodes $p_j$ for
$(a_j,L_j)$ with left masses $b_j>2^jb_0$; this is possible because
\[
p_j\ \ge\ p_0-\sum_{i<j}4L_i=\rho+\frac{4L_j}{1-\tau^{-1}}\ \ge\ \rho+4L_j .
\]
On the other hand $b_j=\int_{p_j-L_j}^{p_j}e^{2a_j(u-p_j)}w(u)\,du\le L_jw(\rho)\le Lw(\rho)$ for all $j$,
a contradiction.

\emph{Conclusion: the doubling inequality.} We have $4/(1-\tau^{-1})=4\tau/(\tau-1)=160\sqrt\Lambda+4$. Fix $s>0$ and put
$N=\lfloor160\sqrt\Lambda\rfloor+5$, $L=s/N$ and $a=2\sqrt\Lambda/L$. Consider the blocks
$[s+(k-1)L,s+kL]$, $0\le k\le N+1$, with masses normalised at $s$. Since $w$ is nonincreasing, the block
$[s-L,s]$ has mass at least $Le^{-2aL}w(s)$, and the block $[2s,2s+L]$ has mass at most
$Le^{2a(s+L)}w(2s)$. If $w(s)>e^{2a(s+2L)}w(2s)$, the first of these masses is larger than the second, so
some adjacent pair between them has strictly decreasing mass. Its common endpoint is a descent node for
$(a,L)$ and is at least $s=NL>4L/(1-\tau^{-1})$, which contradicts Claim~3. Therefore
\[
w(s)\le e^{2a(s+2L)}w(2s)=e^{4\sqrt\Lambda(N+2)}w(2s)\le e^{4\sqrt\Lambda(160\sqrt\Lambda+7)}w(2s)=\Theta_*(\Lambda)\,w(2s).\qedhere
\]
\end{proof}

Monotonicity of $w$ is used only in Claim~3 and in the conclusion of the proof.

\begin{theorem}\label{thm:nec}
Let $W$ satisfy \eqref{eq:standing} and suppose that $B$ satisfies \eqref{eq:RLB} with constant $c$. Then
$c\le1$ and
\[
W(s)\le\Theta_*(c^{-2})\,W(2s)\qquad(s>0).
\]
\end{theorem}

\begin{proof}
\emph{Claim 1: $c\le1$.} By Lemma~\ref{lem:gen}, $B$ generates a contraction semigroup, and by Proposition~\ref{prop:var} the
generator of a contraction semigroup never satisfies \eqref{eq:RLB} with a constant larger than $1$.
Hence $c\le1$.

For the doubling inequality we reduce to scalar weights. Let $e\in\mathcal K$ be a unit vector and
$w_e(s)=\ip{W(s)e}{e}=|e|_s^2$. By \eqref{eq:standing}, $w_e(s)\ge w_-(s)>0$ and $w_e$ is nonincreasing;
in particular $w_e$ is measurable and bounded on compact subsets of $(0,\infty)$, as the definition of
$(H_d)$ requires. \emph{Claim 2: $w_e$ satisfies $(H_c)$.} Let $f\in\cL$ and $a>0$, and put $g=fe$, extended by
$g(0)=0$. Then $g$ is Lipschitz with compact support in $(0,\infty)$, so
$g\in AC_{\rm loc}([0,\infty);\mathcal K)$, and
\[
|g(s)|_s^2=|f(s)|^2w_e(s),\qquad |g'(s)|_s^2=|f'(s)|^2w_e(s)\quad\text{for almost every }s .
\]
Both integrals in Lemma~\ref{lem:reformW}(iii) are finite for this $g$, because the integrands are bounded
and vanish outside the support of $f$. Since $B$ satisfies \eqref{eq:RLB} with constant $c$,
Lemma~\ref{lem:reformW}(iii) gives
\[
\int_0^\infty e^{2as}|f'(s)|^2w_e(s)\,ds\ \ge\ c^2a^2\int_0^\infty e^{2as}|f(s)|^2w_e(s)\,ds ,
\]
which is \eqref{eq:H} for $v=w_e$ and $d=c$.

Since $0<c\le1$, Proposition~\ref{prop:doubling} applies to $w_e$ with $d=c$ and $\Lambda=c^{-2}$, and it
gives $\ip{W(s)e}{e}\le\Theta_*(c^{-2})\ip{W(2s)e}{e}$ for all $s>0$. This holds for every unit vector
$e$, which is the asserted inequality in the Loewner order.
\end{proof}

\subsection{Doubling is sufficient}
If $W$ is doubling with constant $\Theta$, put $\vartheta=\log_2\Theta$ (an exponent for the weight;
norms carry $\vartheta/2$). Then
\begin{equation}\label{eq:P}
W(s)\le\Theta\,\Big(\frac ts\Big)^{\vartheta}\,W(t)\qquad(0<s\le t).
\end{equation}
Indeed, choose $k\ge0$ with $2^ks\le t<2^{k+1}s$; then
$W(t)\ge W(2^{k+1}s)\ge\Theta^{-k-1}W(s)$ and $\Theta^k=2^{k\vartheta}\le(t/s)^\vartheta$. Thus for a
doubling weight the cost of a left translation is polynomial, and this is what the next theorem uses.

\begin{theorem}\label{thm:suff}
Let $W$ satisfy \eqref{eq:standing}.
\begin{enumerate}
\item If \eqref{eq:P} holds with some $\Theta\ge1$ and $\vartheta\ge0$, then $B$ satisfies \eqref{eq:RLB} and
\[
c_{\rm opt}^{-2}\ \le\ (e^{\xi}-1)^2+\Theta\Big(1-\frac{\vartheta}{2\xi}\Big)^{-2}\qquad\text{for every }\xi>\vartheta/2 .
\]
In particular $c_{\rm opt}^{-2}\le(e^\vartheta-1)^2+4\Theta$.
\item If $W(s)\le\Theta W(2s)$ for all $s>0$, then $c_{\rm opt}\ge\frac25\,\Theta^{-1/2}$.
\end{enumerate}
\end{theorem}

The proof solves $h'-ah=k$ forwards from $0$ up to the point $m=\xi/a$ and backwards from infinity
beyond that point. The forward formula is efficient on a short interval because $S$ is contractive, and
in the backward formula the cost of a left translation by $\sigma$, which is polynomial in $1+\sigma/s$,
is absorbed by the factor $e^{-a\sigma}$.

\begin{proof}
By Lemma~\ref{lem:reformW}, $B$ satisfies \eqref{eq:RLB} with constant $c$ if and only if
$\|h'-ah\|_W\ge ca\|h\|_W$ for all $a>0$ and $h\in D(B)$. So we fix $a>0$ and $h\in D(B)$, put
$k=h'-ah\in L^2_W$, and have to prove a bound $a\|h\|_W\le C\|k\|_W$ with $C$ independent of $a$ and $h$;
then $c_{\rm opt}^{-2}\le C^2$. In both cases \eqref{eq:P} holds: in case (i) by hypothesis, and in case
(ii) with $\vartheta=\log_2\Theta$, as shown before the theorem (note that $\Theta\ge1$ there, because
$0<W(2s)\le W(s)\le\Theta W(2s)$). Fix $\xi>0$ and $m=\xi/a$. We estimate $h$ separately on $(0,m)$ and on
$(m,\infty)$.

\emph{Claim 1: $\big(\int_0^m|h(s)|_s^2\,ds\big)^{1/2}\le a^{-1}(e^{\xi}-1)\|k\|_W$.} On $(0,m)$ we solve
$h'-ah=k$ forwards from $0$. Since
$(e^{-ar}h(r))'=e^{-ar}k(r)$ and $h(0)=0$, integration over $(0,s)$ and the substitution $r=s-\sigma$ give
\[
h(s)=\int_0^se^{a(s-r)}k(r)\,dr=\int_0^se^{a\sigma}k(s-\sigma)\,d\sigma .
\]
For $0<s<m$ we have $k(s-\sigma)=(S(\sigma)k)(s)$ if $\sigma<s$ and $(S(\sigma)k)(s)=0$ if $\sigma\ge s$,
so the last integral equals $\int_0^me^{a\sigma}(S(\sigma)k)(s)\,d\sigma$, and the triangle inequality for
the norm $|\cdot|_s$ gives $|h(s)|_s\le\int_0^me^{a\sigma}|(S(\sigma)k)(s)|_s\,d\sigma$. By Minkowski's
integral inequality (the $L^2$-norm in $s$ of an integral over $\sigma$ is at most the integral of the
$L^2$-norms) and by the contractivity of $S$ (Lemma~\ref{lem:gen}),
\begin{equation}\label{eq:forward}
\Big(\int_0^m|h(s)|_s^2\,ds\Big)^{1/2}\le\int_0^me^{a\sigma}\|S(\sigma)k\|_W\,d\sigma
\le\|k\|_W\int_0^me^{a\sigma}\,d\sigma=\frac{e^{\xi}-1}{a}\,\|k\|_W ,
\end{equation}
where we used $am=\xi$.

On $(m,\infty)$ we solve the equation backwards from infinity. \emph{Claim 2: for every $s>0$,}
\begin{equation}\label{eq:back}
|h(s)|_s\le\int_0^\infty e^{-a\sigma}|k(s+\sigma)|_s\,d\sigma .
\end{equation}
To prove this, let $R>s$. Integrating $(e^{-ar}h(r))'=e^{-ar}k(r)$ over $(s,R)$ and multiplying by
$e^{as}$ we obtain $h(s)=e^{-a(R-s)}h(R)-\int_s^Re^{-a(r-s)}k(r)\,dr$, hence
\[
|h(s)|_s\le e^{-a(R-s)}|h(R)|_s+\int_s^Re^{-a(r-s)}|k(r)|_s\,dr .
\]
Here the vector $h(R)$ is measured in the norm at the point $s$, which is larger than the norm at $R$,
and \eqref{eq:P} is needed to control it. Since $\int_0^\infty|h(R)|_R^2\,dR<\infty$, the set of $R$ with
$|h(R)|_R\le1$ is unbounded, so there are $R_n\to\infty$ with $|h(R_n)|_{R_n}\le1$. By \eqref{eq:P} with
$t=R_n$,
\[
e^{-a(R_n-s)}|h(R_n)|_s\le e^{-a(R_n-s)}\,\Theta^{1/2}\Big(\frac{R_n}{s}\Big)^{\vartheta/2}|h(R_n)|_{R_n}
\le e^{-a(R_n-s)}\,\Theta^{1/2}\Big(\frac{R_n}{s}\Big)^{\vartheta/2}\longrightarrow0 .
\]
Taking $R=R_n$, letting $n\to\infty$ and substituting $r=s+\sigma$ we obtain \eqref{eq:back}.

It remains to estimate the right-hand side of \eqref{eq:back} in $L^2(m,\infty)$; this is done
differently in the two cases.

(i) Let $\xi>\vartheta/2$. For $s\ge m$ and $\sigma\ge0$, \eqref{eq:P} with $t=s+\sigma$, together with
$1+\sigma/s\le1+\sigma/m\le e^{\sigma/m}$, gives
\[
|k(s+\sigma)|_s\le\Theta^{1/2}\Big(1+\frac\sigma s\Big)^{\vartheta/2}|k(s+\sigma)|_{s+\sigma}
\le\Theta^{1/2}e^{\vartheta\sigma/(2m)}|k(s+\sigma)|_{s+\sigma} .
\]
We insert this into \eqref{eq:back} and apply Minkowski's integral inequality on $(m,\infty)$. Since
$\int_m^\infty|k(s+\sigma)|_{s+\sigma}^2\,ds\le\|k\|_W^2$ for every $\sigma\ge0$, and since
$a-\vartheta/(2m)=a(1-\vartheta/(2\xi))>0$ by the choice of $\xi$, we get
\[
\Big(\int_m^\infty|h(s)|_s^2\,ds\Big)^{1/2}\le\Theta^{1/2}\int_0^\infty e^{-(a-\vartheta/(2m))\sigma}\,d\sigma\ \|k\|_W
=\frac{\Theta^{1/2}}{a\,(1-\vartheta/(2\xi))}\,\|k\|_W .
\]
Adding the squares of this estimate and of \eqref{eq:forward} gives
\[
a^2\|h\|_W^2\le\Big[(e^\xi-1)^2+\Theta\Big(1-\frac{\vartheta}{2\xi}\Big)^{-2}\Big]\|k\|_W^2 ,
\]
which is the first bound for $c_{\rm opt}^{-2}$. For $\vartheta>0$ the choice $\xi=\vartheta$ gives
$c_{\rm opt}^{-2}\le(e^\vartheta-1)^2+4\Theta$. For $\vartheta=0$ we let $\xi\to0$ and obtain
$c_{\rm opt}^{-2}\le\Theta$, which is at most $4\Theta$.

(ii) Here we use the doubling inequality directly, without passing to a power of $1+\sigma/s$. Let
$s\ge m$, $\sigma\ge0$, and let $j\ge0$ be the integer with $2^js\le s+\sigma<2^{j+1}s$. Applying
$W(r)\le\Theta W(2r)$ successively at $r=s,2s,\dots,2^js$, and then the monotonicity of $W$, we get
\[
W(s)\le\Theta^{j+1}W(2^{j+1}s)\le\Theta^{j+1}W(s+\sigma) .
\]
Moreover $2^j\le1+\sigma/s\le1+\sigma/m$, so $j\le J(\sigma):=\lfloor\log_2(1+\sigma/m)\rfloor$, and since
$\Theta\ge1$,
\[
|k(s+\sigma)|_s\le\Theta^{(J(\sigma)+1)/2}|k(s+\sigma)|_{s+\sigma} .
\]
By \eqref{eq:back} and Minkowski's integral inequality, as in (i),
\[
\Big(\int_m^\infty|h(s)|_s^2\,ds\Big)^{1/2}\le\int_0^\infty e^{-a\sigma}\Theta^{(J(\sigma)+1)/2}\,d\sigma\ \|k\|_W .
\]
We have $J(\sigma)=j$ exactly for $(2^j-1)m\le\sigma<(2^{j+1}-1)m$, and
$\int_{(2^j-1)m}^{\infty}e^{-a\sigma}\,d\sigma=a^{-1}e^{-(2^j-1)\xi}$ because $am=\xi$. Therefore
\[
\int_0^\infty e^{-a\sigma}\Theta^{(J(\sigma)+1)/2}\,d\sigma
\le\frac{\Theta^{1/2}}{a}\Big(1+\sum_{j\ge1}\Theta^{j/2}e^{-(2^j-1)\xi}\Big) .
\]
Choose $\xi=\frac12\log(e\Theta)$, so that $e^{-\xi}=(e\Theta)^{-1/2}$. Since $j\le2^j-1$ and $\Theta\ge1$,
\[
\Theta^{j/2}e^{-(2^j-1)\xi}=\Theta^{(j-(2^j-1))/2}e^{-(2^j-1)/2}\le e^{-(2^j-1)/2} ,
\]
and $\sum_{j\ge1}e^{-(2^j-1)/2}=e^{-1/2}+e^{-3/2}+e^{-7/2}+\dots<0.87$. Hence
$\big(\int_m^\infty|h(s)|_s^2\,ds\big)^{1/2}\le1.87\,\Theta^{1/2}a^{-1}\|k\|_W$. In \eqref{eq:forward} we now
have $e^\xi-1<e^\xi=(e\Theta)^{1/2}$. Adding the squares of the two estimates we obtain
\[
a^2\|h\|_W^2\le\big(e+1.87^2\big)\Theta\,\|k\|_W^2\le\tfrac{25}{4}\,\Theta\,\|k\|_W^2 ,
\]
that is, $a\|h\|_W\le\frac52\Theta^{1/2}\|k\|_W$, and therefore $c_{\rm opt}\ge\frac25\Theta^{-1/2}$.
\end{proof}

\begin{corollary}\label{cor:char}
Let $W$ satisfy \eqref{eq:standing}. Then $B$ satisfies \eqref{eq:RLB} if and only if $W$ is doubling, and
\[
\tfrac25\,\Theta_W^{-1/2}\ \le\ c_{\rm opt}\ \le\ 1,\qquad \log\Theta_W\ \le\ 640\,c_{\rm opt}^{-2}+28\,c_{\rm opt}^{-1}.
\]
Moreover $c_{\rm opt}\to1$ as $\Theta_W\to1$, uniformly in $W$.
\end{corollary}

\begin{proof}
Combine Theorems~\ref{thm:nec} and~\ref{thm:suff}. For the last assertion take $\vartheta=\log_2\Theta_W<4$ and
$\xi=\sqrt\vartheta$ in Theorem~\ref{thm:suff}(i):
$c_{\rm opt}^{-2}\le(e^{\sqrt\vartheta}-1)^2+2^\vartheta(1-\sqrt\vartheta/2)^{-2}$, which tends to $1$ as $\vartheta\to0$.
\end{proof}

For scalar weights the lower bound for $c_{\rm opt}$ can be improved, with Muckenhoupt's weighted Hardy
inequalities \cite{Muck} in place of the explicit solution formulas.

\begin{proposition}\label{prop:scalar}
Let $w:(0,\infty)\to(0,\infty)$ be nonincreasing and let $B$ be the generator of the right shift on
$L^2((0,\infty),w\,ds)$. If $\Theta_w<\infty$, then $c_{\rm opt}\ge(e\,\Theta_w)^{-1/2}$.
\end{proposition}

\begin{proof}
Write $\Theta=\Theta_w$, fix $a>0$, let $w_a(u)=e^{2au}w(u)$ and $m=\log(e\Theta)/(2a)$. By
Lemma~\ref{lem:reformW}(iii), $c_{\rm opt}^{-2}=\sup_{a>0}a^2C_a$, where $C_a$ is the best constant in
$\int_0^\infty|f|^2w_a\le C_a\int_0^\infty|f'|^2w_a$ for locally absolutely continuous $f$ with $f(0)=0$ and
$f,f'\in L^2(w_a)$. Since $w$ is doubling, it is bounded below by a negative power of $u$ at infinity
(by \eqref{eq:P}), so $\int^\infty w_a^{-1}<\infty$ and $\int^\infty w_a=\infty$. Hence for every
admissible $f$ we have $f'\in L^1(m,\infty)$ by Cauchy--Schwarz, so $f(\infty)$ exists, and $f\in L^2(w_a)$
forces $f(\infty)=0$. Muckenhoupt's inequalities \cite{Muck} on $(0,m)$ (for $f(0)=0$) and on
$(m,\infty)$ (for $f(\infty)=0$) give $C_a\le4\max\{\mathcal B_0,\mathcal B_\infty\}$ with
\[
\mathcal B_0=\sup_{0<r<m}\int_r^mw_a\int_0^rw_a^{-1},\qquad \mathcal B_\infty=\sup_{r>m}\int_m^rw_a\int_r^\infty w_a^{-1}.
\]
For $y\le r\le x$ we have $w(x)/w(y)\le1$, hence
$\int_r^mw_a\int_0^rw_a^{-1}\le\int_r^m\!\int_0^re^{2a(x-y)}\,dy\,dx\le e^{2am}/(4a^2)=e\Theta/(4a^2)$. Further,
\[
\int_m^rw_a\int_r^\infty w_a^{-1}=\iint_{m<x<r<y}e^{-2a(y-x)}\frac{w(x)}{w(y)}\,dy\,dx .
\]
If $2^kx\le y<2^{k+1}x$ with $k\ge0$, then $w(x)/w(y)\le\Theta^{k+1}$. The part of the integral with $k=0$
is at most $\Theta\iint_{x<r<y}e^{-2a(y-x)}=\Theta/(4a^2)$. For $k\ge1$ we enlarge the region to
$\{x\ge m,\ y\ge2^kx\}$ and obtain the bound
\[
\Theta^{k+1}\,\frac{e^{-2a(2^k-1)m}}{4a^2(2^k-1)}=\frac{\Theta^{k+1}(e\Theta)^{-(2^k-1)}}{4a^2(2^k-1)}\le\frac{\Theta}{4a^2}\,\frac{e^{-(2^k-1)}}{2^k-1} ,
\]
because $k\le2^k-1$. Since $1+\sum_{k\ge1}e^{-(2^k-1)}/(2^k-1)<1.39<e$, we get $\mathcal B_\infty\le e\Theta/(4a^2)$.
Hence $a^2C_a\le e\Theta$.
\end{proof}

Since $e^{-1/2}>0.6$, this improves the constant $\frac25$ of Theorem~\ref{thm:suff}(ii) for scalar weights.
By Proposition~\ref{prop:sharp}(i) below, it is sharp up to the factor $2\sqrt e$.
We obtain the characterisation announced in the Introduction.

\begin{corollary}\label{cor:doubling}
Let $w:(0,\infty)\to(0,\infty)$ be nonincreasing and let $B$ be the generator of the right shift on
$L^2((0,\infty),w\,ds)$. Then $B$ satisfies \eqref{eq:RLB} if and only if $w$ is doubling, and
\[
(e\,\Theta_w)^{-1/2}\ \le\ c_{\rm opt}\ \le\ 1,\qquad \log\Theta_w\ \le\ 640\,c_{\rm opt}^{-2}+28\,c_{\rm opt}^{-1}.
\]
The shift satisfies
\eqref{eq:LB} if and only if $0<\inf w\le\sup w<\infty$. Hence, among these shifts, the gap between
\eqref{eq:RLB} and \eqref{eq:LB} consists exactly of the doubling weights with $\inf w=0$ or
$\sup w=\infty$.
\end{corollary}

\begin{proof}
This is the case $\mathcal K=\C$ of Corollaries~\ref{cor:char} and~\ref{cor:LBshift}, together with
Proposition~\ref{prop:scalar}.
\end{proof}

\begin{example}\label{ex:weights}
(a) The weights $(1+s)^{-\alpha}$ and $s^{-\alpha}$ ($\alpha>0$) are doubling with $\Theta_w=2^\alpha$.
So is every bounded nonincreasing weight $w=(1+s)^{-\alpha}L(s)$ with $L$ slowly varying \cite{BGT},
since then $w(s)/w(2s)\to2^\alpha$ as $s\to\infty$, and $w(s)/w(2s)\le w(0+)/w(2R)$ on $(0,R]$; for instance
$(1+s)^{-\alpha}e^{\frac12\sin\log(1+s)}$ with $\alpha>\frac12$. Staircases which are constant on
$(0,1)$ and drop by a fixed factor at $s=2^k$, $k\ge0$, are doubling as well. All these shifts satisfy
\eqref{eq:RLB} but not \eqref{eq:LB}.

(b) By \eqref{eq:P}, a doubling weight satisfies $w(t)\ge\Theta_w^{-1}(s/t)^{\vartheta}w(s)$ for
$s\le t$, where $\vartheta=\log_2\Theta_w$, so it decays at most polynomially. Hence \eqref{eq:RLB} fails for $w=e^{-\varepsilon s}$, for
$w=e^{-s^\gamma}$ ($0<\gamma<1$) and for $w=e^{-\log^2(1+s)}$.
\end{example}

The two estimates of Corollaries~\ref{cor:char} and~\ref{cor:doubling} are sharp in order, but for different families of
weights: the step weights attain the order of the first, and the power weights that of the second.

\begin{proposition}\label{prop:sharp}
Let $B$ be the generator of the right shift on $L^2((0,\infty),w\,ds)$.
\begin{enumerate}
\item For $\Theta\ge1$ the weight $w=\mathbf 1_{(0,1)}+\Theta^{-1}\mathbf 1_{[1,\infty)}$ has
$\Theta_w=\Theta$ and
\[
c_{\rm opt}=\frac{2\sqrt\Theta}{1+\Theta}\ \le\ \frac{2}{\sqrt\Theta}.
\]
\item For $w=(1+s)^{-\alpha}$ we have $\Theta_w=2^\alpha$ and $c_{\rm opt}=c_\alpha$, so that
$\log\Theta_w\sim4\log2\cdot c_{\rm opt}^{-2}$ as $\alpha\to\infty$.
\end{enumerate}
\end{proposition}

\begin{proof}
(i) Let $r=\Theta^{-1}$; clearly $\Theta_w=\Theta$. For $h\in D(B)$ put $N=\|h\|_w^2$ and $E=\|h'\|_w^2$.
Integration by parts gives $\|h'-ah\|_w^2=E+a^2N-a(1-r)|h(1)|^2$, so by Lemma~\ref{lem:reformW}(ii),
\eqref{eq:RLB} with constant $c\le1$ is equivalent to
\begin{equation}\label{eq:stepineq}
E+a^2b^2N\ \ge\ a(1-r)|h(1)|^2\qquad(a>0,\ h\in D(B)),\qquad b=\sqrt{1-c^2}.
\end{equation}
For $k>0$, expanding $\int_0^1|h'-kh|^2\ge0$ and $\int_1^\infty|h'+kh|^2\ge0$ gives
\[
E+k^2N\ \ge\ k(1+r)|h(1)|^2 .
\]
Taking $k=ab$ we see that \eqref{eq:stepineq} holds if $b(1+r)\ge1-r$. On the other hand, the function
$h_k(u)=\sinh(ku)/\sinh k$ on $[0,1]$, $h_k(u)=e^{-k(u-1)}$ on $[1,\infty)$, belongs to $D(B)$, and
$h_k(1)=1$, $E+k^2N=k(\coth k+r)$. If $b(1+r)<1-r$, then $h_k$ with $k=ab$ violates \eqref{eq:stepineq} for
large $a$, because $\coth(ab)\to1$. Hence
$c_{\rm opt}(w)^2=1-(1-r)^2/(1+r)^2=4r/(1+r)^2$.

(ii) We have $\Theta_w=\sup_s\big((1+2s)/(1+s)\big)^\alpha=2^\alpha$, and $c_{\rm opt}=c_\alpha$ by
Theorem~\ref{thm:main} and Remark~\ref{rem:sharpness}. Finally $c_\alpha^{-2}=(2+\alpha)^2/(4+4\alpha)\sim\alpha/4$.
\end{proof}

\subsection{The minimum modulus and the defect}

\begin{theorem}\label{thm:m}
Let $W$ satisfy \eqref{eq:standing} and let $W$ be doubling with constant $\Theta$; put
$\vartheta=\log_2\Theta$. (If $B$ satisfies \eqref{eq:RLB} with constant $c$, one can take
$\Theta=\Theta_*(c^{-2})$.)
\begin{enumerate}
\item For all $u,t>0$ we have $W(u+t)\ge\Theta^{-1}\big(\frac{u}{u+t}\big)^{\vartheta}W(u)$. Consequently
\[
\|S(t)h\|_W^2\ \ge\ \Theta^{-1}\int_0^\infty\Big(\frac{u}{u+t}\Big)^{\vartheta}|h(u)|_u^2\,du\qquad(h\in L^2_W,\ t\ge0),
\]
and $\|S(t)h\|_W\ge\Theta^{-1/2}(1+t/\rho)^{-\vartheta/2}\|h\|_W$ if $h=0$ almost everywhere on $(0,\rho)$.
\item The following are equivalent:
\begin{enumerate}
\item[(a)] $m_S(t)>0$ for some $t>0$;
\item[(b)] $N:=\sup_{s>0}\|W(s)\|<\infty$;
\item[(c)] $m_S(t)\ge\big(w_-(s_0)/(N\Theta)\big)^{1/2}(1+t/s_0)^{-\vartheta/2}$ for all $t\ge0$ and $s_0>0$.
\end{enumerate}
\end{enumerate}
Hence either $m_S(t)=0$ for every $t>0$, which happens exactly when $W$ is unbounded at $0$, or
$m_S$ has a polynomial lower bound.
\end{theorem}

\begin{proof}
Recall from the beginning of the previous subsection that a weight which is doubling with constant
$\Theta$ satisfies \eqref{eq:P} with $\vartheta=\log_2\Theta$, and that $\Theta\ge1$. The statement in
parentheses is Theorem~\ref{thm:nec}.

(i) Replacing $(s,t)$ by $(u,u+t)$ in \eqref{eq:P} we get
$W(u)\le\Theta\big(\frac{u+t}{u}\big)^{\vartheta}W(u+t)$, which is the first assertion. Inserting it into
\eqref{eq:normS} gives
\[
\|S(t)h\|_W^2=\int_0^\infty|h(u)|_{u+t}^2\,du\ \ge\ \Theta^{-1}\int_0^\infty\Big(\frac{u}{u+t}\Big)^{\vartheta}|h(u)|_u^2\,du .
\]
If $h=0$ almost everywhere on $(0,\rho)$, only $u\ge\rho$ contribute to the last integral. The function
$u\mapsto u/(u+t)$ is nondecreasing, so $u/(u+t)\ge\rho/(\rho+t)=(1+t/\rho)^{-1}$ for $u\ge\rho$, and
therefore $\|S(t)h\|_W^2\ge\Theta^{-1}(1+t/\rho)^{-\vartheta}\|h\|_W^2$.

(ii) We prove (a)$\Rightarrow$(b)$\Rightarrow$(c)$\Rightarrow$(a), using the description of $m_S$ in
Lemma~\ref{lem:m}.

(a)$\Rightarrow$(b): Let $m_S(t)>0$ for some $t>0$. By Lemma~\ref{lem:m}, $\mu(u,t)\ge m_S(t)^2$ for almost
every $u>0$, that is, $W(u+t)\ge m_S(t)^2W(u)$. For almost every $u\in(0,t)$ this gives, by the
monotonicity of $W$,
\[
W(u)\le m_S(t)^{-2}W(u+t)\le m_S(t)^{-2}W(t),\qquad\text{hence}\qquad\|W(u)\|\le m_S(t)^{-2}\|W(t)\| .
\]
The function $u\mapsto\|W(u)\|$ is nonincreasing, because $0\le W(u')\le W(u)$ for $u\le u'$. Since every
$u>0$ lies to the right of some point of $(0,t)$ at which the last bound holds, the bound holds for all
$u>0$, and $N\le m_S(t)^{-2}\|W(t)\|<\infty$.

(b)$\Rightarrow$(c): Fix $s_0>0$ and put $\eta=w_-(s_0)/N$; then $0<\eta\le1$, because
$w_-(s_0)\le\|W(s_0)\|\le N$. For $t=0$ the assertion is $1\ge(\eta/\Theta)^{1/2}$, which is true. Let
$t>0$. \emph{Claim:}
\begin{equation}\label{eq:mulower}
\mu(u,t)\ \ge\ \frac{\eta}{\Theta}\Big(\frac{s_0}{s_0+t}\Big)^{\vartheta}\qquad(u>0);
\end{equation}
then Lemma~\ref{lem:m} gives (c), because $s_0/(s_0+t)=(1+t/s_0)^{-1}$. For $u\ge s_0$, part (i) and the
monotonicity of $u\mapsto u/(u+t)$ give
$W(u+t)\ge\Theta^{-1}\big(\frac{s_0}{s_0+t}\big)^{\vartheta}W(u)$, which implies \eqref{eq:mulower} since
$\eta\le1$. For $u<s_0$ we use first the monotonicity of $W$, then part (i) at the point $s_0$, then
$W(s_0)\ge w_-(s_0)I$, and finally $W(u)\le NI$:
\[
W(u+t)\ge W(s_0+t)\ge\Theta^{-1}\Big(\frac{s_0}{s_0+t}\Big)^{\vartheta}W(s_0)
\ge\Theta^{-1}\Big(\frac{s_0}{s_0+t}\Big)^{\vartheta}w_-(s_0)I
\ge\Theta^{-1}\Big(\frac{s_0}{s_0+t}\Big)^{\vartheta}\eta\,W(u) .
\]
This is \eqref{eq:mulower} for $u<s_0$.

(c)$\Rightarrow$(a) is clear, since the right-hand side of (c) is positive.

For the final statement, suppose that (b) fails. Then (a) fails, that is, $m_S(t)=0$ for every $t>0$; and
since $\|W(s)\|$ is nonincreasing in $s$, (b) fails exactly when $\|W(s)\|\to\infty$ as $s\to0$. If (b)
holds, then (c) is a polynomial lower bound for $m_S$.
\end{proof}

Part (i) is the explicit form, for these shifts, of the polynomial bound which
Theorem~\ref{thm:rel} gives for general semigroups (with the exponent $\vartheta/2$ in place of
$\beta$), and (ii) is the dichotomy of Corollary~\ref{cor:dichotomy}. Invertibility of the operators
$W(s)$ cannot be dropped in (ii); see Example~\ref{ex:directsum}.

\begin{proposition}\label{prop:defect}
Let $W$ satisfy \eqref{eq:standing} and be doubling. Then for every $\lambda\in\C_-$ the range of
$\lambda-B$ is closed and has codimension $\dim\mathcal K$; its orthogonal complement is
$\{e^{\bar\lambda s}W(s)^{-1}x:\ x\in \mathcal K\}$.
\end{proposition}

\begin{proof}
The range is closed by Theorem~\ref{thm:suff}. Let $a=-\re\lambda$ and take the inner product of $\mathcal K$
linear in the first variable. If $u\perp\rg(\lambda-B)$, then $v=Wu\in L^2_{\rm loc}((0,\infty);\mathcal K)$ satisfies
$\int\ip{\lambda h+h'}{v}\,ds=0$ for all smooth $h$ with compact support in $(0,\infty)$, that is,
$v'=\bar\lambda v$, so $v=e^{\bar\lambda s}x$ for some $x\in \mathcal K$. Conversely let
$u_x=e^{\bar\lambda s}W(s)^{-1}x$. By \eqref{eq:P} and monotonicity,
$W(s)^{-1}\le\Theta\max\{1,s^\vartheta\}W(1)^{-1}$, so
$\|u_x\|_W^2=\int e^{-2as}\ip{W(s)^{-1}x}{x}\,ds<\infty$. For $h\in D(B)$ and $R>0$,
$\int_0^R\ip{\lambda h+h'}{Wu_x}\,ds=\int_0^R\big(e^{\lambda s}\ip{h(s)}{x}\big)'ds=e^{\lambda R}\ip{h(R)}{x}$, and
$|\ip{h(R)}{x}|\le\ip{W(R)^{-1}x}{x}^{1/2}|h(R)|_R\le CR^{\vartheta/2}|h(R)|_R$ for $R\ge1$. Hence
$e^{\lambda R_n}\ip{h(R_n)}{x}\to0$ along a sequence $R_n\to\infty$ with $|h(R_n)|_{R_n}\le1$, and $u_x\perp\rg(\lambda-B)$, and
$x\mapsto u_x$ is injective and linear. So the orthogonal complement is the image of $\mathcal K$ under this
map, and its dimension is $\dim\mathcal K$.
\end{proof}

\subsection{The homogeneous power weight}
Let $\alpha>0$. Via the unitary map $h\mapsto s^{-\alpha/2}h$ onto $L^2(0,\infty)$, the right shift on
$L^2((0,\infty),s^{-\alpha}ds)$ is the semigroup
\[
(T(t)g)(s)=\Big(1-\frac ts\Big)^{\alpha/2}g(s-t)\ \ (s>t),\qquad(T(t)g)(s)=0\ \ (s\le t),
\]
with generator $-\frac{d}{ds}-\frac{\alpha}{2s}$. It is the limit of the semigroups $T_\alpha$ of
Theorem~\ref{thm:main} under the dilations $s\mapsto\nu s$, $\nu\to\infty$.

\begin{theorem}\label{thm:hom}
Let $\alpha>0$, $w(s)=s^{-\alpha}$, and let $S$ be the right shift on $L^2_w=L^2((0,\infty),s^{-\alpha}ds)$,
with generator $B$.
\begin{enumerate}
\item $S$ is a $C_0$-semigroup of contractions, $S(t)h\to0$ as $t\to\infty$ for every $h$, and
\[
\|S(t)h\|_w^2=\int_0^\infty\Big(\frac{u}{u+t}\Big)^{\alpha}|h(u)|^2u^{-\alpha}\,du .
\]
\item $m_S(t)=0$ for every $t>0$.
\item $B$ satisfies \eqref{eq:RLB} with the optimal constant $c_\alpha=2\sqrt{1+\alpha}/(2+\alpha)$. For
every $\lambda=-a+ib\in\C_-$ equality $\|(\lambda-B)h\|_w=c_\alpha a\|h\|_w$ holds for
$h(s)=e^{-ibs}s^{\alpha+1}e^{-\kappa s}$, $\kappa=a\alpha/(\alpha+2)$.
\item For every $\lambda\in\C_-$ the range of $\lambda-B$ is closed and its orthogonal complement is
spanned by $e^{\bar\lambda s}s^{\alpha}$.
\end{enumerate}
\end{theorem}

\begin{proof}
The weight $w$ is positive and nonincreasing, so it satisfies \eqref{eq:standing} with
$\mathcal K=\C$, and $|x|_s^2=s^{-\alpha}|x|^2$. Moreover $w(s)=(t/s)^\alpha w(t)$, so \eqref{eq:P} holds
with $\Theta=1$ and $\vartheta=\alpha$, and $w$ is doubling with $\Theta_w=2^\alpha$.

We prove (i), (ii) and (iv) first, since they are short, and then (iii).

(i) By Lemma~\ref{lem:gen}, $S$ is a $C_0$-semigroup of contractions, and \eqref{eq:normS} reads
\[
\|S(t)h\|_w^2=\int_0^\infty|h(u)|^2(u+t)^{-\alpha}\,du=\int_0^\infty\Big(\frac{u}{u+t}\Big)^{\alpha}|h(u)|^2u^{-\alpha}\,du .
\]
The integrand is dominated by the integrable function $|h(u)|^2u^{-\alpha}$ and tends to $0$ pointwise as
$t\to\infty$, so $S(t)h\to0$ by dominated convergence.

(ii) In the notation of Lemma~\ref{lem:m} we have $\mu(u,t)=w(u+t)/w(u)=(u/(u+t))^\alpha$. For fixed
$t>0$ this tends to $0$ as $u\to0$, so $\operatorname{ess\,inf}_{u>0}\mu(u,t)=0$, and $m_S(t)=0$ by
Lemma~\ref{lem:m}.

(iv) This is Proposition~\ref{prop:defect} with $\mathcal K=\C$, where $W(s)^{-1}x=s^{\alpha}x$.

(iii) Let $c_{\rm opt}$ be the optimal constant in \eqref{eq:RLB} for $B$. We determine it by comparing $w$
with the translated weights $w_\varepsilon(s)=w(s+\varepsilon)=(\varepsilon+s)^{-\alpha}$,
$\varepsilon>0$, which are bounded and can be reduced to the weight $(1+s)^{-\alpha}$ of
Theorem~\ref{thm:main}. Let $S_\varepsilon$ be the right shift on $L^2_{w_\varepsilon}$ and
$B_\varepsilon$ its generator.

\emph{Claim 1: for every $\varepsilon>0$ the optimal constant in \eqref{eq:RLB} for
$B_\varepsilon$ is $c_\alpha$.} We have $w_\varepsilon(s)=\varepsilon^{-\alpha}w_1(s/\varepsilon)$ with
$w_1(s)=(1+s)^{-\alpha}$. Let $(Dh)(s)=\varepsilon^{(\alpha-1)/2}h(s/\varepsilon)$. The substitution
$s=\varepsilon r$ gives
\[
\|Dh\|_{w_\varepsilon}^2=\int_0^\infty\varepsilon^{\alpha-1}|h(s/\varepsilon)|^2\,\varepsilon^{-\alpha}(1+s/\varepsilon)^{-\alpha}\,ds
=\int_0^\infty|h(r)|^2(1+r)^{-\alpha}\,dr=\|h\|_{w_1}^2 ,
\]
so $D$ is a unitary map from $L^2_{w_1}$ onto $L^2_{w_\varepsilon}$. Furthermore
$(S_\varepsilon(t)Dh)(s)=\varepsilon^{(\alpha-1)/2}h((s-t)/\varepsilon)\mathbf 1_{(t,\infty)}(s)=(DS_1(t/\varepsilon)h)(s)$,
that is, $S_\varepsilon(t)=DS_1(t/\varepsilon)D^{-1}$, and therefore
$B_\varepsilon=\varepsilon^{-1}DB_1D^{-1}$. For $\lambda\in\C_-$ and $h\in D(B_1)$ it follows that
\[
\|(\lambda-B_\varepsilon)Dh\|_{w_\varepsilon}=\varepsilon^{-1}\|(\varepsilon\lambda-B_1)h\|_{w_1} ,\qquad
|\re\lambda|\,\|Dh\|_{w_\varepsilon}=\varepsilon^{-1}|\re(\varepsilon\lambda)|\,\|h\|_{w_1} .
\]
Since $\varepsilon\lambda$ runs through $\C_-$ when $\lambda$ does, $B_\varepsilon$ satisfies \eqref{eq:RLB}
with a constant $c$ if and only if $B_1$ does. Finally, $B_1$ is unitarily equivalent to the generator
$A_\alpha$ of $T_\alpha$ (Section~\ref{sec:proofmain}), whose optimal constant is $c_\alpha$ by Theorem~\ref{thm:main} and
Remark~\ref{rem:sharpness}.

\emph{Claim 2: $c_{\rm opt}\le c_\alpha$.} By the last assertion of Lemma~\ref{lem:reformW}, every
constant with which $B$ satisfies \eqref{eq:RLB} is also admissible for $B_\varepsilon$. Hence
$c_{\rm opt}$ is at most the optimal constant for $B_\varepsilon$, which is $c_\alpha$.

\emph{Claim 3: $c_{\rm opt}\ge c_\alpha$.} We let $\varepsilon\to0$. Let $a>0$ and $h\in D(B)$. Since
$w_\varepsilon\le w$, the functions $h$ and $h'$ belong to $L^2_{w_\varepsilon}$, so $h\in D(B_\varepsilon)$
by Lemma~\ref{lem:gen}. Lemma~\ref{lem:reformW}(ii) for the weight $w_\varepsilon$ and the constant
$c_\alpha$ gives
\[
\int_0^\infty|h'-ah|^2s^{-\alpha}\,ds\ \ge\ \int_0^\infty|h'-ah|^2(s+\varepsilon)^{-\alpha}\,ds
\ \ge\ c_\alpha^2a^2\int_0^\infty|h|^2(s+\varepsilon)^{-\alpha}\,ds .
\]
As $\varepsilon$ decreases to $0$, $(s+\varepsilon)^{-\alpha}$ increases to $s^{-\alpha}$, and by monotone
convergence the right-hand side tends to $c_\alpha^2a^2\|h\|_w^2$. Thus
$\|h'-ah\|_w\ge c_\alpha a\|h\|_w$ for all $a>0$ and $h\in D(B)$, which by Lemma~\ref{lem:reformW} is
\eqref{eq:RLB} for $B$ with constant $c_\alpha$. Together with the previous paragraph,
$c_{\rm opt}=c_\alpha$.

\emph{Claim 4: equality holds for the function $h$ in the statement.} Let $\lambda=-a+ib\in\C_-$ and let $h$ be the function in the
statement. Then $h$ is continuously differentiable on $[0,\infty)$ with $h(0)=0$, and
$|h|^2s^{-\alpha}=s^{\alpha+2}e^{-2\kappa s}$ and
$|h'|^2s^{-\alpha}\le C(s^{\alpha}+s^{\alpha+2})e^{-2\kappa s}$ are integrable, so $h\in D(B)$. Put
$k=e^{ib\cdot}h=s^{\alpha+1}e^{-\kappa s}$. As in the proof of Lemma~\ref{lem:reformW},
$\|(\lambda-B)h\|_w=\|k'-ak\|_w$. Since $k'=\big(\frac{\alpha+1}{s}-\kappa\big)k$,
\[
\|(\lambda-B)h\|_w^2=\|k'-ak\|_w^2=\int_0^\infty\Big(\frac{\alpha+1}{s}-(\kappa+a)\Big)^2s^{\alpha+2}e^{-2\kappa s}\,ds .
\]
Write $I_p=\int_0^\infty s^pe^{-2\kappa s}\,ds=\Gamma(p+1)(2\kappa)^{-p-1}$, so that
$\|h\|_w^2=I_{\alpha+2}$ and
\[
I_{\alpha+1}=\frac{2\kappa}{\alpha+2}\,I_{\alpha+2},\qquad I_{\alpha}=\frac{4\kappa^2}{(\alpha+1)(\alpha+2)}\,I_{\alpha+2} .
\]
Expanding the square we obtain
\[
\|k'-ak\|_w^2=(\alpha+1)^2I_\alpha-2(\alpha+1)(\kappa+a)I_{\alpha+1}+(\kappa+a)^2I_{\alpha+2}
=\Big((\kappa+a)^2-\frac{4(\alpha+1)}{\alpha+2}\,a\kappa\Big)I_{\alpha+2} .
\]
With $\kappa=a\alpha/(\alpha+2)$ and $\kappa+a=2a(\alpha+1)/(\alpha+2)$ the factor in front of
$I_{\alpha+2}$ equals
\[
\frac{4a^2(\alpha+1)^2}{(\alpha+2)^2}-\frac{4a^2\alpha(\alpha+1)}{(\alpha+2)^2}=\frac{4(1+\alpha)}{(2+\alpha)^2}\,a^2=c_\alpha^2a^2 ,
\]
so that $\|(\lambda-B)h\|_w^2=c_\alpha^2a^2\|h\|_w^2$.
\end{proof}

In contrast with $T_\alpha$, where the optimal constant is not attained (Remark~\ref{rem:sharpness}), the
extremal function $s^{\alpha/2+1}e^{-\kappa s}$ of the unweighted picture now satisfies the boundary
condition at $s=0$. By (i) no nonzero orbit of $S$ decays faster than $t^{-\alpha/2}$, while
$m_S\equiv0$: the degeneration of the minimum modulus comes from the singularity of the weight at
$s=0$ and is not related to the size of the defect.

\subsection{Further examples}

\begin{example}[Staircases]\label{ex:staircase}
Fix $\Theta>1$. For $k\ge1$ let $w_k$ be the right-continuous step function which equals $1$ on
$(0,2^{-k})$ and drops by the factor $\Theta$ at each of the points $2^{-k},2^{-k+1},\dots,2^{-1}$;
thus $w_k=\Theta^{-k}$ on $[\frac12,\infty)$. Let $S_k$ be the right shift on
$L^2((0,\infty),w_k\,ds)$. Every interval $(s,2s]$ contains at most one of the points $2^{-i}$, so the
doubling constant of $w_k$ is $\Theta$ for every $k$. By Corollary~\ref{cor:char}, the generator of
$S_k$ satisfies \eqref{eq:RLB} with a constant $c(\Theta)>0$ which does not depend on $k$, and
$c(\Theta)\to1$ as $\Theta\to1$; the defect is one by Proposition~\ref{prop:defect}. On the other hand,
Lemma~\ref{lem:m} gives $m_{S_k}(t)\ge\Theta^{-k/2}$ for all $t\ge0$, with equality for $t\ge\frac12$.
So each $S_k$ satisfies \eqref{eq:LB}, but only with constants $c_1\le\Theta^{-k/2}$: for a fixed
constant in \eqref{eq:RLB}, the optimal constant in \eqref{eq:LB} can be arbitrarily small.
\end{example}

\begin{example}[Infinite defect]\label{ex:directsum}
Let $T(t)=\bigoplus_{n\ge1}T_\alpha(nt)$ on $\bigoplus_{n\ge1}L^2(0,\infty)$. This is a strongly stable
contraction semigroup whose generator is $\bigoplus_nnA_\alpha$ with its maximal domain. Since
$\|(\lambda-nA_\alpha)x_n\|=n\|(\lambda/n-A_\alpha)x_n\|\ge c_\alpha|\re\lambda|\,\|x_n\|$, it satisfies
\eqref{eq:RLB} with the optimal constant $c_\alpha$, while (Section~\ref{sec:proofmain})
$m_T(t)\le\inf_n(1+nt)^{-\alpha/2}=0$ for every $t>0$. Here $\rg(\lambda-A)$ has infinite codimension. Up to unitary equivalence, $T$ is the right shift
with the bounded operator weight $W(s)=\operatorname{diag}\big((1+ns)^{-\alpha}\big)_{n\ge1}$ on
$\mathcal K=\ell^2$, for which $W(s)$ is not boundedly invertible; so Theorem~\ref{thm:m}(ii) fails
without the last condition in \eqref{eq:standing}.
\end{example}

\begin{example}[Rotating weights]\label{ex:rot}
The operators $W(s)$ need not commute. Let $R(\theta)$ be the rotation of $\R^2$ by the angle $\theta$,
and for $\alpha>0$, $0<q<1$ and $0<|p|\le\alpha\sqrt q/(1-q)$ let
\[
W(s)=s^{-\alpha}\,R(p\log s)\begin{pmatrix}1&0\\0&q\end{pmatrix}R(p\log s)^T\qquad(s>0).
\]
Differentiating, one finds that $W'(s)\le0$ if and only if $p^2(1-q)^2\le\alpha^2q$, so $W$ satisfies
\eqref{eq:standing}. Since $qs^{-\alpha}I\le W(s)\le s^{-\alpha}I$, \eqref{eq:P} holds with $\Theta=1/q$
and $\vartheta=\alpha$. Hence \eqref{eq:RLB} holds with $c_{\rm opt}\ge((e^\alpha-1)^2+4/q)^{-1/2}$ by
Theorem~\ref{thm:suff}(i), the defect is two by Proposition~\ref{prop:defect}, and $m_S\equiv0$ on
$(0,\infty)$ by Theorem~\ref{thm:m}, because $W$ is unbounded at $0$.
\end{example}

\section{Polynomial lower bounds for orbits}\label{sec:orbits}

We now turn to general semigroups. The squared norm along any orbit satisfies the Hardy family
\eqref{eq:H}, as if it were the weight of a right shift satisfying \eqref{eq:RLB}; this is the first
part of the proof of Theorem~\ref{thm:rel} below. Proposition~\ref{prop:doubling} then shows that it is
essentially doubling.

\subsection{The main estimate and its converse}

\begin{theorem}\label{thm:rel}
Let $T$ be a $C_0$-semigroup on $H$ with $\|T(t)\|\le M$ for all $t\ge0$, whose generator satisfies
\eqref{eq:RLB} with constant $c$. Put $\Lambda=\max\{1,(M/c)^2\}$, $\Theta_*=\Theta_*(\Lambda)$ and
$\beta=\beta_*(\Lambda)$ as in \eqref{eq:Thetastar}. Then
\[
\|T(t)x\|\ \ge\ M^{-1}\Theta_*^{-1/2}\Big(\frac st\Big)^{\beta}\|T(s)x\|\qquad(x\in H,\ 0<s\le t).
\]
\end{theorem}

\begin{proof}
Fix $x\in H$ and let $q(u)=\|T(u)x\|^2$ for $u\ge0$. The function $q$ is continuous, hence measurable and
bounded on compact sets, so that the definition of $(H_d)$ applies to it. The proof has three parts: we
show that $q$ satisfies $(H_c)$, we replace $q$ by a comparable nonincreasing function, and we apply
Proposition~\ref{prop:doubling} to that function.

\emph{Claim 1: if $\psi:(0,\infty)\to\C$ is Lipschitz with compact
support in $(0,\infty)$, then $y=\int_0^\infty\psi(u)T(u)x\,du$ belongs to $D(A)$ and
$Ay=-\int_0^\infty\psi'(u)T(u)x\,du$.} To see this, extend $\psi$ by zero to $\R$. For $\varepsilon>0$ we
have $T(\varepsilon)y=\int_0^\infty\psi(u)T(u+\varepsilon)x\,du=\int_0^\infty\psi(u-\varepsilon)T(u)x\,du$,
because $\psi(u-\varepsilon)=0$ for $u\le\varepsilon$. Hence
\[
\frac{T(\varepsilon)y-y}{\varepsilon}=\int_0^\infty\frac{\psi(u-\varepsilon)-\psi(u)}{\varepsilon}\,T(u)x\,du .
\]
The difference quotients of $\psi$ are bounded by its Lipschitz constant, they vanish outside a fixed
compact set when $\varepsilon\le1$, and they converge to $-\psi'(u)$ at every point where $\psi$ is
differentiable, that is, almost everywhere. Since $\|T(u)x\|$ is bounded on compact sets, dominated
convergence shows that the right-hand side converges to $-\int_0^\infty\psi'(u)T(u)x\,du$ as
$\varepsilon\to0$, and the claim follows from the definition of the generator.

\emph{Claim 2: $q$ satisfies $(H_c)$}; only \eqref{eq:RLB} is used here, not the boundedness of
$T$. Let $f\in\cL$, $a>0$ and $g(u)=e^{au}f(u)$, so that $g$ is Lipschitz with compact support in
$(0,\infty)$. For $\eta\in\R$ put
\[
Y(\eta)=\int_0^\infty e^{-i\eta u}g(u)T(u)x\,du .
\]
Claim~1, applied to $\psi=e^{-i\eta\cdot}g$, for which $\psi'=e^{-i\eta u}(g'-i\eta g)$, gives
$Y(\eta)\in D(A)$ and
\[
(-a+i\eta-A)Y(\eta)=\int_0^\infty e^{-i\eta u}\big((-a+i\eta)g+g'-i\eta g\big)T(u)x\,du
=\int_0^\infty e^{-i\eta u}\big(g'(u)-ag(u)\big)T(u)x\,du .
\]
By \eqref{eq:RLB} with $\lambda=-a+i\eta$,
\[
c^2a^2\|Y(\eta)\|^2\le\|(-a+i\eta-A)Y(\eta)\|^2\qquad(\eta\in\R).
\]
The $H$-valued functions $gT(\cdot)x$ and $(g'-ag)T(\cdot)x$, extended by zero to $\R$, are bounded with
compact support, so they belong to $L^1(\R;H)\cap L^2(\R;H)$, and $Y$ and $(-a+i\eta-A)Y(\eta)$ are their
Fourier transforms. We integrate the last inequality over $\eta\in\R$ and use Plancherel's theorem in
$L^2(\R;H)$, which is available because $H$ is a Hilbert space. After division by $2\pi$ this gives
\[
c^2a^2\int_0^\infty|g(u)|^2q(u)\,du\ \le\ \int_0^\infty|g'(u)-ag(u)|^2q(u)\,du .
\]
Since $|g|^2=e^{2au}|f|^2$ and $g'-ag=e^{au}f'$, this is \eqref{eq:H} for $v=q$ and $d=c$.

\emph{Claim 3: the function $v(u)=\sup_{r\ge u}q(r)$ is nonincreasing, satisfies $(H_d)$ with
$d=\min\{1,c/M\}$, and $q\le v\le M^2q$.} We need $v$ because Proposition~\ref{prop:doubling} requires a
nonincreasing function, and $q$ need not be monotone if $M>1$. Then $v$ is nonincreasing and
\[
q\le v\le M^2q ,
\]
because $q(r)=\|T(r-u)T(u)x\|^2\le M^2q(u)$ for $r\ge u$. For $a>0$ and $f\in\cL$ we use first $v\ge q$,
then $(H_c)$ for $q$, and then $q\ge M^{-2}v$:
\[
\int_0^\infty|f'|^2e^{2au}v\,du\ \ge\ \int_0^\infty|f'|^2e^{2au}q\,du\ \ge\ c^2a^2\int_0^\infty|f|^2e^{2au}q\,du
\ \ge\ \frac{c^2}{M^2}\,a^2\int_0^\infty|f|^2e^{2au}v\,du .
\]
So $v$ satisfies $(H_{c/M})$, and hence $(H_d)$ with $d=\min\{1,c/M\}$; the minimum is taken because
Proposition~\ref{prop:doubling} requires $d\le1$. Note that $d^{-2}=\max\{1,(M/c)^2\}=\Lambda$.

By Proposition~\ref{prop:doubling}, $v(r)\le\Theta_*v(2r)$ for all $r>0$. Let $0<s\le t$ and
$j=\lceil\log_2(t/s)\rceil$, so that $j\ge0$, $t\le2^js$ and $j<\log_2(t/s)+1$. Since $v$ is nonincreasing
and $\Theta_*\ge1$,
\[
v(t)\ \ge\ v(2^js)\ \ge\ \Theta_*^{-j}v(s)\ \ge\ \Theta_*^{-1}\,\Theta_*^{-\log_2(t/s)}v(s)=\Theta_*^{-1}\Big(\frac st\Big)^{\log_2\Theta_*}v(s) .
\]
By \eqref{eq:Thetastar}, $\log_2\Theta_*=2\beta$. Using $q\ge M^{-2}v$ on the left and $v\ge q$ on the
right we obtain
\[
q(t)\ \ge\ M^{-2}\Theta_*^{-1}\Big(\frac st\Big)^{2\beta}q(s) ,
\]
and taking square roots gives the assertion.
\end{proof}

For contraction semigroups $M=1$ and $c\le1$ (Proposition~\ref{prop:var}), so $\Lambda=c^{-2}$ and
$\beta\le482\,c^{-2}$. The next theorem contains the converse, and with Theorem~\ref{thm:rel} it proves
Theorem~\ref{thm:intro-rel}.

\begin{theorem}\label{thm:equiv}
For a bounded $C_0$-semigroup $T$ on a Hilbert space the following are equivalent.
\begin{enumerate}
\item The generator satisfies \eqref{eq:RLB} for some $c>0$.
\item There is $\delta>0$ such that $\|T(2t)x\|\ge\delta\|T(t)x\|$ for all $t>0$ and $x\in H$.
\item There are $K>0$ and $\beta\ge0$ such that \eqref{eq:rel} holds.
\end{enumerate}
The implication \textup{(ii)}$\Rightarrow$\textup{(i)} holds on every Banach space, with
$c\ge3\delta^2/(16M)$ if $\|T(t)\|\le M$.
\end{theorem}

\begin{proof}
(i)$\Rightarrow$(iii) is Theorem~\ref{thm:rel}, and (iii)$\Rightarrow$(ii) follows with $t=2s$. Assume
(ii); letting $t\to0$ we see that $\delta\le1$. Let $\lambda=-a+i\eta\in\C_-$, $x\in D(A)$ and
$z=(\lambda-A)x$. From $T(r)x=e^{\lambda r}x-\int_0^re^{\lambda(r-\sigma)}T(\sigma)z\,d\sigma$ we get
$\|T(r)x-e^{\lambda r}x\|\le\frac Ma(1-e^{-ar})\|z\|$ for $r\ge0$. Fix $s>0$ and put $\varrho=e^{-as}$.
Using this estimate at $r=2s$ and at $r=s$ in $\|T(2s)x\|\ge\delta\|T(s)x\|$ we obtain
\[
(\delta\varrho-\varrho^2)\|x\|\ \le\ \frac Ma\big(\delta(1-\varrho)+1-\varrho^2\big)\|z\| .
\]
Choose $s$ such that $\varrho=\delta/2$. The left-hand side is $\frac{\delta^2}4\|x\|$, and
$\delta(1-\varrho)+1-\varrho^2=1+\delta-\frac34\delta^2\le\frac43$. Hence
$\|z\|\ge\frac{3\delta^2}{16M}\,a\|x\|$.
\end{proof}

\begin{remark}\label{rem:Trho}
The power $\delta^2$ in Theorem~\ref{thm:equiv} cannot be improved, even for contraction semigroups on
Hilbert spaces. Let $0<\rho<1$, $\gamma=\sqrt2\rho$, and on $\C\oplus L^2(0,\infty)$ let
\[
T_\rho(t)(x,f)=\big(e^{-t}x,\ f(\cdot-t)\mathbf 1_{(t,\infty)}+\gamma x\,e^{-(t-\cdot)}\mathbf 1_{(0,t)}\big).
\]
This is a $C_0$-semigroup with $\|T_\rho(t)(x,f)\|^2=\|f\|^2+|x|^2(\rho^2+(1-\rho^2)e^{-2t})$, hence
contractive, and the largest $\delta$ in \textup{(ii)} satisfies
$\delta^2=\min_{0<r<1}\frac{\rho^2+(1-\rho^2)r^2}{\rho^2+(1-\rho^2)r}=\frac{2\rho}{1+\rho}$. Its
generator is $A_\rho(x,f)=(-x,-f')$ with domain $\{(x,f):f\in H^1(0,\infty),\ f(0)=\gamma x\}$, and for
$\lambda=-a+i\eta$ and $g=e^{i\eta\cdot}f$ we have
$\|(\lambda-A_\rho)(x,f)\|^2=|\lambda+1|^2|x|^2+\|g'\|^2+a^2\|g\|^2+a|g(0)|^2$. Since
$\inf\{\|g'\|^2+k^2\|g\|^2:\ g(0)=\gamma x\}=k\gamma^2|x|^2$ for $k>0$ (as in the proof of
Proposition~\ref{prop:sharp}(i)), \eqref{eq:RLB} holds with constant $c$ if and only if
$b^2a^2-2a(1-\rho^2(1+b))+1\ge0$ for all $a>0$, where $b=\sqrt{1-c^2}$, that is, if and only if
$b\ge(1-\rho^2)/(1+\rho^2)$. Thus $c_{\rm opt}(T_\rho)=2\rho/(1+\rho^2)$. Hence $c_{\rm opt}(T_\rho)/\delta^2\to1$ as $\rho\to0$.
\end{remark}

\subsection{Consequences}

\begin{corollary}\label{cor:inj}
Let $T$ be a bounded $C_0$-semigroup on $H$ satisfying \eqref{eq:RLB}. Then every $T(t)$ is injective, and
for every $x\ne0$ there is $k_x>0$ with $\|T(t)x\|\ge k_x(1+t)^{-\beta}$ for all $t\ge0$, where $\beta$ is
the exponent of Theorem~\ref{thm:rel}.
\end{corollary}

\begin{proof}
If $T(t)x=0$, then $T(s)x=0$ for $0<s\le t$ by Theorem~\ref{thm:rel}, and $x=\lim_{s\to0}T(s)x=0$. For
$x\ne0$ choose $s\in(0,1]$ with $\|T(u)x\|\ge\|x\|/2$ on $[0,s]$ and apply Theorem~\ref{thm:rel} for
$t\ge s$.
\end{proof}

\begin{corollary}\label{cor:uniform}
Let $T$, $M$, $\Theta_*$ and $\beta$ be as in Theorem~\ref{thm:rel}, and put $K=M^{-1}\Theta_*^{-1/2}$.
\begin{enumerate}
\item For $x\in D(A)\setminus\{0\}$ and $t\ge0$,
\[
\|T(t)x\|\ \ge\ \frac K2\Big(1+\frac{2Mt\,\|Ax\|}{\|x\|}\Big)^{-\beta}\|x\| .
\]
In particular $\|T(t)x\|\ge\frac K2(1+2M\|A\|t)^{-\beta}\|x\|$ for all $x$ if $A$ is bounded.
\item For $s>0$, $y\in\overline{\rg T(s)}$ and $t\ge0$,
$\|T(t)y\|\ge K\big(s/(s+t)\big)^{\beta}\|y\|$.
\item If $\|T(s_0)x\|\ge\mu\|x\|$ for all $x\in H$ and some $s_0>0$, $\mu>0$, then
$\|T(t)x\|\ge\mu K\min\{1,(s_0/t)^\beta\}\|x\|$ for all $t>0$ and $x\in H$.
\end{enumerate}
\end{corollary}

\begin{proof}
(i) If $Ax=0$, then $T(t)x=x$. Otherwise let $s=\|x\|/(2M\|Ax\|)$. For $t\le s$ we have
$\|T(t)x-x\|\le\int_0^t\|T(r)Ax\|\,dr\le\|x\|/2$, so $\|T(t)x\|\ge\|x\|/2$. For $t\ge s$,
Theorem~\ref{thm:rel} gives $\|T(t)x\|\ge K(s/t)^\beta\|x\|/2$. Finally $s/t\ge(1+t/s)^{-1}$ and $K\le1$.

(ii) For $y=T(s)x$ apply Theorem~\ref{thm:rel} with the times $s\le s+t$, and extend to the closure by
continuity.

(iii) For $t\le s_0$, $\mu\|x\|\le\|T(s_0-t)T(t)x\|\le M\|T(t)x\|$, and $K\le1/M$. For $t\ge s_0$ apply
Theorem~\ref{thm:rel} with $s=s_0$.
\end{proof}

The constants in (iii) depend on $s_0$ and $\mu$, and by the scaling argument of the Introduction this
cannot be avoided; see also Example~\ref{ex:staircase}. Taking the infimum over unit vectors in
Theorem~\ref{thm:rel} gives $m_T(t)\ge K(s/t)^\beta m_T(s)$ for $0<s\le t$, and with (iii) we obtain
the following dichotomy.

\begin{corollary}\label{cor:dichotomy}
Let $T$ be a bounded $C_0$-semigroup on $H$ satisfying \eqref{eq:RLB}. Then either $m_T(t)=0$ for every
$t>0$, or there is $C>0$ with $m_T(t)\ge C(1+t)^{-\beta}$ for all $t\ge0$, where $\beta$ is the exponent
of Theorem~\ref{thm:rel}.
\end{corollary}

For an arbitrary $C_0$-semigroup $m_T$ is supermultiplicative, so that $m_T(s_0)>0$ for one $s_0>0$
gives $m_T(t)\ge Ce^{-rt}$ for some $C,r>0$; semigroups with this property are studied in \cite{BG}.
Corollary~\ref{cor:dichotomy} says that under \eqref{eq:RLB} the exponential bound improves to a
polynomial one.

\begin{remark}[The exponent]\label{rem:sharp}
For $0<c\le1$ let $\beta_{\rm opt}(c)$ be the infimum of all $\beta$ for which there is $K>0$ such that
\eqref{eq:rel} holds for every contraction semigroup on a Hilbert space satisfying \eqref{eq:RLB} with
constant $c$. Then, for $0<c<1$,
\begin{equation}\label{eq:betaopt}
\frac{1+\sqrt{1-c^2}}{c^2}-1\ \le\ \beta_{\rm opt}(c)\ \le\ 482\,c^{-2},
\end{equation}
so $\beta_{\rm opt}(c)\asymp c^{-2}$ as $c\to0$. The upper bound is Theorem~\ref{thm:rel}. For the lower
bound let $\alpha=2(1+\sqrt{1-c^2})/c^2-2$, which is the positive solution of $c_\alpha=c$. The semigroup
$T_\alpha$ is unitarily equivalent to the right shift $S$ on $L^2((0,\infty),(1+s)^{-\alpha}ds)$, and for
$h=\mathbf 1_{(0,1)}$ we have $\|S(t)h\|^2=\int_0^1(1+u+t)^{-\alpha}du\le(1+t)^{-\alpha}$ and
$\|S(1)h\|>0$. So \eqref{eq:rel} with $s=1$ and $t\to\infty$ forces $\beta\ge\alpha/2$.
\end{remark}

\section{A discrete analogue}\label{sec:discrete}
For a contraction $V$ on a Hilbert space consider
\begin{align}
\|(z-V)x\|&\ge c\,(1-|z|)\,\|x\| \qquad (|z|<1,\ x\in H), \label{eq:RLBd}\\
\|V^nx\|&\ge c_1\|x\| \qquad (n\in\mathbb N,\ x\in H). \label{eq:LBd}
\end{align}
As in the continuous case, \eqref{eq:LBd} implies \eqref{eq:RLBd}: from\\
$z^nx-V^nx=\sum_{k=0}^{n-1}z^{n-1-k}V^k(z-V)x$ we get $c_1\|x\|\le|z|^n\|x\|+\|(z-V)x\|/(1-|z|)$, and
$n\to\infty$ gives \eqref{eq:RLBd} with $c=c_1$. The point $z=0$ is admissible in \eqref{eq:RLBd}, so
\eqref{eq:RLBd} forces
\[
\|Vx\|\ge c\,\|x\|\qquad(x\in H);
\]
in particular $c\le1$, and $c=1$ forces $V$ to be an isometry. The following theorem is the discrete
counterpart of Theorem~\ref{thm:main}; it shows that \eqref{eq:RLBd} does not imply \eqref{eq:LBd}.
\begin{theorem}\label{thm:discrete}
Let $\alpha>0$ and let $V$ be the weighted unilateral shift on $\ell^2(\mathbb N_0)$,
\[
Ve_n=w_ne_{n+1},\qquad w_n=\Big(\frac{n+1}{n+1+\alpha}\Big)^{1/2}.
\]
Then $V$ is a contraction, $V^nx\to0$ for every $x$ (so \eqref{eq:LBd} fails), and for every $|z|<1$
\begin{equation}\label{eq:exactdisc}
\min_{\|x\|=1}\|(z-V)x\|=\frac{\alpha+2-\sqrt{\alpha^2+4(\alpha+1)|z|^2}}{2\sqrt{\alpha+1}} .
\end{equation}
Consequently \eqref{eq:RLBd} holds with the optimal constant $c=1/\sqrt{1+\alpha}$, and
$\min_{\|x\|=1}\|(z-V)x\|/(1-|z|)\to c_\alpha$ as $|z|\to1$, the constant of
Theorem~\ref{thm:main}.
\end{theorem}

\begin{proof}
\emph{Claim 1: $V$ is a contraction and $V^kx\to0$.} Clearly $\|V\|=\sup_nw_n\le1$.
Put $p_n=w_n^2$ and $\omega_n=\prod_{k<n}p_k=\Gamma(n+1)\Gamma(1+\alpha)/\Gamma(n+1+\alpha)$, which
decreases to $0$. Then $\|V^kx\|^2=\sum_n(\omega_{n+k}/\omega_n)|x_n|^2\to0$ by dominated convergence.

\emph{Claim 2: it suffices to consider $z=r\in[0,1)$ and real $y\ge0$ with finite support.}
Let $z=re^{i\theta}$, $0\le r<1$. With $x_n=e^{-in\theta}y_n$ we get
$|((z-V)x)_n|=|ry_n-w_{n-1}y_{n-1}|$ ($w_{-1}y_{-1}:=0$), and replacing $y_n$ by $|y_n|$ does not
increase this. Hence it suffices to bound, for real $y\ge0$ with finite support,
\[
Q(y):=\|(r-V)y\|^2=\sum_{n\ge0}(r^2+p_n)y_n^2-2r\sum_{n\ge0}w_ny_ny_{n+1}.
\]
For $r=0$, $Q(y)=\sum p_ny_n^2\ge p_0\|y\|^2=\|y\|^2/(1+\alpha)$, with equality for $y=e_0$.
Let $0<r<1$.

\emph{Claim 3 (ground state representation): for any positive sequence $(\varphi_n)$ and
finitely supported $y$,} expanding the squares gives
\begin{align*}
&Q(y)=\sum_{n\ge0}rw_n\varphi_n\varphi_{n+1}\Big(\frac{y_n}{\varphi_n}-\frac{y_{n+1}}{\varphi_{n+1}}\Big)^2
+\sum_{n\ge0}F_n\,y_n^2,\\
&F_n=r^2+p_n-rw_n\frac{\varphi_{n+1}}{\varphi_n}-rw_{n-1}\frac{\varphi_{n-1}}{\varphi_n},
\end{align*}
with the last term absent for $n=0$. Note that $F_n\varphi_n=(J\varphi)_n$, $J=(r-V)^*(r-V)$.

\emph{Claim 4: for a suitable $\varphi\in\ell^2$ all $F_n$ are equal to
$\mu=(\alpha+2-D)^2/(4(\alpha+1))$, which gives \eqref{eq:exactdisc}.}
Let $q\in(0,1)$ be the positive root of $rq^2+\alpha q-r(\alpha+1)=0$,
i.e.\ $rq=\tfrac12(D-\alpha)$ with $D=\sqrt{\alpha^2+4(\alpha+1)r^2}$ ($q<1$ since $r<1$), and set
\[
\varphi_0=1,\qquad \varphi_{n+1}=w_nu_n\varphi_n,\qquad u_n=q\,\frac{n+2+\alpha}{n+1}.
\]
Then $rw_n\varphi_{n+1}/\varphi_n=rp_nu_n=rq\frac{n+2+\alpha}{n+1+\alpha}$ and
$rw_{n-1}\varphi_{n-1}/\varphi_n=r/u_{n-1}=\frac rq\frac{n}{n+1+\alpha}$ (also for $n=0$). Hence
\[
(n+1+\alpha)F_n=n\Big(1+r^2-rq-\frac rq\Big)+\Big(r^2(1+\alpha)+1-rq(2+\alpha)\Big),
\]
and the quadratic equation for $q$ ($\frac rq(1+\alpha)=\alpha+rq$) shows that the constant term equals
$(1+\alpha)$ times the coefficient of $n$. Thus $F_n\equiv\mu:=1+r^2-rq-r/q$ for all $n$. Using
$r/q=(rq+\alpha)/(\alpha+1)$ and $rq=\frac12(D-\alpha)$ one computes
\[
\mu=\frac{1+(\alpha+1)r^2-(\alpha+2)rq}{\alpha+1}=\frac{(\alpha+2-D)^2}{4(\alpha+1)} .
\]
The identity gives $Q(y)\ge\mu\|y\|^2$ for finitely supported $y$, hence for all $y$ by density
($V$ is bounded). Moreover $\varphi_{n+1}/\varphi_n=w_nu_n\to q<1$, so $\varphi\in\ell^2$, and
$J\varphi=\mu\varphi$ shows that the bound is attained. Since $D\le\alpha+2$, this proves
\eqref{eq:exactdisc} (for $r=0$ it agrees with the value $1/\sqrt{1+\alpha}$ found above).

\emph{Claim 5: the optimal constant and the limit.} The function
$f(r)=\alpha+2-D(r)$ is concave on $[0,1]$ ($D$ is convex) and $f(1)=0$, so
$f(r)/(1-r)=(f(r)-f(1))/(1-r)$ is nondecreasing. Its value at $r=0$ is $2$ and its limit at $r=1$
is $D'(1)=4(\alpha+1)/(\alpha+2)$. Dividing by $2\sqrt{\alpha+1}$ gives both claims.
\end{proof}

\begin{remark}\label{rem:discrete}
(a) The ground state $\varphi_n\asymp q^nn^{1+\alpha/2}$ is the discrete counterpart of
$x^{l+1}e^{-\kappa x}$. Unlike the continuous case, it satisfies the boundary condition, so the bound is
attained, and $1-|z|$ is not the binding scale near $z=0$.

(b) The weights in Theorem~\ref{thm:discrete} were chosen so that the ground state is explicit. The
weight sequence $\omega_n=\|V^ne_0\|^2\sim\Gamma(1+\alpha)\,n^{-\alpha}$ is, up to a factor bounded above
and below, $(n+1)^{-\alpha}$, the restriction of the weight of Theorem~\ref{thm:main} to the integers.
Property \eqref{eq:RLBd} does not depend on this choice. Let $V'$ be the weighted shift with
$V'e_n=\big(\frac{n+1}{n+2}\big)^{\alpha/2}e_{n+1}$, so that
$\|V'^ke_n\|^2=\big(\frac{n+1}{n+k+1}\big)^{\alpha}$. Then $V'=DVD^{-1}$ with
$D=\operatorname{diag}(d_n)$ and $d_n^2=r_n:=(n+1)^{-\alpha}/\omega_n$. With $t=1/(n+1)$ we have
$r_{n+1}/r_n=(1+\alpha t)/(1+t)^{\alpha}$, which is $\le1$ for $\alpha\ge1$ and $\ge1$ for
$\alpha\le1$ by Bernoulli's inequality. So $(r_n)$ is monotone, with $r_0=1$ and
$r_n\to1/\Gamma(1+\alpha)$. Hence $\|D\|\,\|D^{-1}\|=\gamma_\alpha^{-1}$ with
$\gamma_\alpha=\min\{\Gamma(1+\alpha),1/\Gamma(1+\alpha)\}^{1/2}$, and
\[
\|(z-V')x\|=\|D(z-V)D^{-1}x\|\ \ge\ \gamma_\alpha\min_{\|y\|=1}\|(z-V)y\|\,\|x\| .
\]
In particular $V'$ satisfies \eqref{eq:RLBd} with $c=\gamma_\alpha/\sqrt{1+\alpha}$, and $V'^kx\to0$ for
every $x$.

(c) Theorem~\ref{thm:discrete} is related to Theorem~\ref{thm:main} through the cogenerator. In
Section~\ref{sec:cogen} we show that \eqref{eq:RLB} for the generator implies
\eqref{eq:RLBd} for the cogenerator (Proposition~\ref{prop:cogen}), and that the shift $V$ of
Theorem~\ref{thm:discrete} is unitarily equivalent to the cogenerator of the right shift on
$L^2((0,\infty),s^{-\alpha}ds)$ (Theorem~\ref{thm:cogen-hom}).
\end{remark}

\section{The cogenerator}\label{sec:cogen}

Let $A$ generate a contraction semigroup $T$ on $H$. Its cogenerator is the contraction
$V=(A+1)(A-1)^{-1}=I+2(A-1)^{-1}$; see \cite[Section~III.8]{SzNF}. 

\begin{proposition}\label{prop:cogen}
If $A$ satisfies \eqref{eq:RLB} with constant $c$, then
\[
\|(z-V)u\|\ \ge\ \frac{c}{2(1+c)}\,(1-|z|^2)\,\|u\|\qquad(|z|<1,\ u\in H).
\]
In particular $V$ satisfies \eqref{eq:RLBd} with constant $c/(2+2c)$.
\end{proposition}

\begin{proof}
Let $u\in H$ and $x=(A-1)^{-1}u$, so that $Vu=u+2x$. For $|z|<1$ put $\lambda=(z+1)/(z-1)$. Then
$\re\lambda=-(1-|z|^2)/|1-z|^2<0$ and
$(z-V)u=(z-1)(A-1)x-2x=(z-1)(A-\lambda)x$. By \eqref{eq:RLB},
$\|(z-V)u\|\ge c\,\frac{1-|z|^2}{|1-z|}\|x\|$, and $2\|x\|=\|(V-z)u+(z-1)u\|\ge|1-z|\,\|u\|-\|(z-V)u\|$. Hence
\[
\|(z-V)u\|\Big(1+\frac{c\,(1-|z|^2)}{2|1-z|}\Big)\ \ge\ \frac c2\,(1-|z|^2)\,\|u\| ,
\]
and $(1-|z|^2)/|1-z|\le1+|z|\le2$.
\end{proof}

For the homogeneous shift of Theorem~\ref{thm:hom} the cogenerator can be identified.

\begin{theorem}\label{thm:cogen-hom}
Let $\alpha>0$, let $S$ be the right shift on $L^2_w=L^2((0,\infty),s^{-\alpha}ds)$, $V$ its cogenerator,
and $e_0(s)=s^{\alpha}e^{-s}$. Then the vectors $V^ne_0$, $n\ge0$, form an orthogonal basis of $L^2_w$, and
\[
\frac{\|V^ne_0\|_w^2}{\|e_0\|_w^2}=\rho_n:=\frac{n!\,\Gamma(1+\alpha)}{\Gamma(n+1+\alpha)}\qquad(n\ge0).
\]
Consequently $V$ is unitarily equivalent to the weighted shift $V_\alpha$ on $\ell^2(\N_0)$ given by
$V_\alpha e_n=\big(\frac{n+1}{n+1+\alpha}\big)^{1/2}e_{n+1}$, that is, to the shift of Theorem~\ref{thm:discrete}.
\end{theorem}

\begin{proof}
Let $B$ be the generator of $S$. Then $V=(B+1)(B-1)^{-1}=I+2(B-1)^{-1}=I-2R(1,B)$, and the resolvent is
the Laplace transform of the semigroup:
\[
(R(1,B)h)(s)=\int_0^\infty e^{-t}(S(t)h)(s)\,dt=\int_0^se^{-t}h(s-t)\,dt=\int_0^se^{-(s-r)}h(r)\,dr .
\]
The idea of the proof is to transfer $V$ first, by the Laplace transform, to a multiplication operator
on a space of holomorphic functions on the right half-plane, and then, by a Cayley transform, to
multiplication by the variable $\zeta$ on a weighted Bergman space on the unit disc, where the monomials
form an orthogonal basis.

\emph{Claim 1: the Laplace transform maps $L^2_w$ isometrically, up to a constant
factor, into a weighted Bergman space on $\C_+=\{\re\lambda>0\}$, and turns $V$ into multiplication by
$(\lambda-1)/(\lambda+1)$.} Let $h\in L^2_w$ and $p>0$. By the
Cauchy--Schwarz inequality,
\[
\int_0^\infty e^{-ps}|h(s)|\,ds=\int_0^\infty\big(e^{-ps}s^{\alpha/2}\big)\big(|h(s)|s^{-\alpha/2}\big)\,ds
\le\|h\|_w\Big(\int_0^\infty e^{-2ps}s^{\alpha}\,ds\Big)^{1/2}<\infty ,
\]
and
$\int_0^\infty e^{-2ps}|h|^2\,ds\le\sup_{s>0}(s^\alpha e^{-2ps})\,\|h\|_w^2<\infty$. By the first estimate,
$\hat h(\lambda)=\int_0^\infty e^{-\lambda s}h(s)\,ds$ is defined and holomorphic on $\C_+$. By both
estimates, the function $e^{-ps}h(s)$, extended by zero to $\R$, belongs to $L^1(\R)\cap L^2(\R)$; its
Fourier transform is $y\mapsto\hat h(p+iy)$, and Plancherel's theorem gives
\[
\int_\R|\hat h(p+iy)|^2\,dy=2\pi\int_0^\infty e^{-2ps}|h(s)|^2\,ds\qquad(p>0).
\]
We multiply by $p^{\alpha-1}$ and integrate over $p>0$. On the right-hand side we interchange the
integrals by Tonelli's theorem and use
$\int_0^\infty p^{\alpha-1}e^{-2ps}\,dp=\Gamma(\alpha)(2s)^{-\alpha}$. With $\lambda=p+iy$ we obtain
\begin{equation}\label{eq:bergmanhp}
\int_{\C_+}|\hat h(\lambda)|^2(\re\lambda)^{\alpha-1}\,dA(\lambda)
=2\pi\,\Gamma(\alpha)\int_0^\infty|h(s)|^2(2s)^{-\alpha}\,ds=2^{1-\alpha}\pi\,\Gamma(\alpha)\,\|h\|_w^2 ,
\end{equation}
where $dA$ is area measure. By the formula for the resolvent above, $R(1,B)h$ is the convolution of $h$
with the function $e^{-s}$ on $(0,\infty)$, whose Laplace transform is $1/(\lambda+1)$. Hence the Laplace
transform of $R(1,B)h$ is $\hat h(\lambda)/(\lambda+1)$, and since $V=I-2R(1,B)$,
\begin{equation}\label{eq:Vhat}
\widehat{Vh}(\lambda)=\Big(1-\frac{2}{\lambda+1}\Big)\hat h(\lambda)=\frac{\lambda-1}{\lambda+1}\,\hat h(\lambda)\qquad(\lambda\in\C_+).
\end{equation}

\emph{Claim 2: after a Cayley transform, $V$ becomes multiplication by $\zeta$ on a weighted Bergman space
on the unit disc $\D$; see \eqref{eq:Phiprop}.} For a holomorphic function
$F$ on $\C_+$ let
\[
(\mathcal CF)(\zeta)=\frac{2}{(1-\zeta)^{\alpha+1}}\,F\Big(\frac{1+\zeta}{1-\zeta}\Big)\qquad(\zeta\in\D),
\]
with the principal branch of the power; note that $\re(1-\zeta)>0$ on $\D$. The map
$\zeta\mapsto\lambda=(1+\zeta)/(1-\zeta)$ is a conformal bijection of $\D$ onto $\C_+$ with
\[
\re\lambda=\frac{1-|\zeta|^2}{|1-\zeta|^2},\qquad\frac{d\lambda}{d\zeta}=\frac{2}{(1-\zeta)^2},\qquad
\lambda-1=\frac{2\zeta}{1-\zeta},\qquad\lambda+1=\frac{2}{1-\zeta} .
\]
Thus $dA(\lambda)=4|1-\zeta|^{-4}dA(\zeta)$ and $(\lambda-1)/(\lambda+1)=\zeta$. Since
$|\mathcal CF(\zeta)|^2=4|1-\zeta|^{-2\alpha-2}|F(\lambda)|^2$, the change of variables gives
\[
\int_{\C_+}|F|^2(\re\lambda)^{\alpha-1}\,dA(\lambda)
=\int_\D|F(\lambda)|^2\,\frac{(1-|\zeta|^2)^{\alpha-1}}{|1-\zeta|^{2\alpha-2}}\,\frac{4}{|1-\zeta|^{4}}\,dA(\zeta)
=\int_\D|\mathcal CF|^2(1-|\zeta|^2)^{\alpha-1}\,dA(\zeta),
\]
and clearly $\mathcal C\big(\frac{\lambda-1}{\lambda+1}\,F\big)=\zeta\cdot\mathcal CF$.
Let $\mathcal A_\alpha$ be the space of holomorphic functions $G$ on $\D$ with
$\|G\|_{\mathcal A_\alpha}^2=\int_\D|G|^2(1-|\zeta|^2)^{\alpha-1}dA<\infty$, and put $\Phi h=\mathcal C\hat h$. By
\eqref{eq:bergmanhp} and \eqref{eq:Vhat}, $\Phi:L^2_w\to\mathcal A_\alpha$ is linear,
\begin{equation}\label{eq:Phiprop}
\|\Phi h\|_{\mathcal A_\alpha}^2=2^{1-\alpha}\pi\,\Gamma(\alpha)\,\|h\|_w^2,\qquad \Phi(Vh)=\zeta\cdot\Phi h .
\end{equation}

\emph{Claim 3: the vectors $V^ne_0$ are mutually orthogonal, with the norms in the statement.} First, $e_0\in L^2_w$, because $\|e_0\|_w^2=\int_0^\infty s^{\alpha}e^{-2s}\,ds<\infty$. We have
\[
\hat e_0(\lambda)=\int_0^\infty s^{\alpha}e^{-(\lambda+1)s}\,ds=\Gamma(\alpha+1)(\lambda+1)^{-(\alpha+1)}
=\Gamma(\alpha+1)\Big(\frac{1-\zeta}{2}\Big)^{\alpha+1},
\]
so $\Phi e_0$ is the constant function $2^{-\alpha}\Gamma(\alpha+1)$, and
$\Phi(V^ne_0)=2^{-\alpha}\Gamma(\alpha+1)\,\zeta^n$ by \eqref{eq:Phiprop}. The monomials are mutually
orthogonal in $\mathcal A_\alpha$, because the weight $(1-|\zeta|^2)^{\alpha-1}$ is rotation invariant, and
in polar coordinates, with $t=r^2$,
\[
\|\zeta^n\|_{\mathcal A_\alpha}^2=2\pi\int_0^1r^{2n+1}(1-r^2)^{\alpha-1}dr=\pi\int_0^1t^n(1-t)^{\alpha-1}dt=\pi\,\frac{n!\,\Gamma(\alpha)}{\Gamma(n+1+\alpha)} .
\]
By \eqref{eq:Phiprop} and polarisation, $\Phi$ preserves inner products up to the factor
$2^{1-\alpha}\pi\Gamma(\alpha)$. Hence the vectors $V^ne_0$ are mutually orthogonal and
\[
\frac{\|V^ne_0\|_w^2}{\|e_0\|_w^2}=\frac{\|\zeta^n\|^2_{\mathcal A_\alpha}}{\|1\|^2_{\mathcal A_\alpha}}
=\frac{n!\,\Gamma(\alpha)}{\Gamma(n+1+\alpha)}\cdot\frac{\Gamma(1+\alpha)}{\Gamma(\alpha)}=\rho_n .
\]

\emph{Claim 4: the vectors $V^ne_0$ span a dense subspace of $L^2_w$.} We show that the monomials are
complete in $\mathcal A_\alpha$. Let $G=\sum_na_n\zeta^n\in\mathcal A_\alpha$. On each disc $\{|\zeta|<r\}$, $0<r<1$,
the power series converges uniformly, and the orthogonality of the monomials on circles gives
\[
\int_{|\zeta|<r}G\,\overline{\zeta^n}\,(1-|\zeta|^2)^{\alpha-1}\,dA=a_n\int_{|\zeta|<r}|\zeta|^{2n}(1-|\zeta|^2)^{\alpha-1}\,dA .
\]
Letting $r\to1$ we get $\ip{G}{\zeta^n}_{\mathcal A_\alpha}=a_n\|\zeta^n\|^2_{\mathcal A_\alpha}$ for every
$n$. So a function in $\mathcal A_\alpha$ which is orthogonal to all monomials vanishes. If $h\in L^2_w$
is orthogonal to all $V^ne_0$, then $\Phi h$ is orthogonal to all monomials, hence $\Phi h=0$, and $h=0$
by \eqref{eq:Phiprop}.

By Claims~3 and~4, the vectors
$u_n=V^ne_0/\|V^ne_0\|_w$ form an orthonormal basis of $L^2_w$, and
\[
Vu_n=\frac{\|V^{n+1}e_0\|_w}{\|V^ne_0\|_w}\,u_{n+1}=\Big(\frac{\rho_{n+1}}{\rho_n}\Big)^{1/2}u_{n+1}=\Big(\frac{n+1}{n+1+\alpha}\Big)^{1/2}u_{n+1} .
\]
Hence the unitary operator from $L^2_w$ onto $\ell^2(\N_0)$ which maps $u_n$ to $e_n$ intertwines $V$
with $V_\alpha$.
\end{proof}

\begin{remark}
Comparing Laplace transforms one finds $V^ne_0=\rho_n\,s^{\alpha}e^{-s}L_n^{(\alpha)}(2s)$, where
$L_n^{(\alpha)}$ are the Laguerre polynomials; with this formula Theorem~\ref{thm:cogen-hom} also follows
from the orthogonality relations and the completeness of the Laguerre polynomials in
$L^2((0,\infty),x^{\alpha}e^{-x}dx)$ \cite[Chapter~V]{Szego}. 
\end{remark}

\begin{corollary}\label{cor:cogen-sharp}
Let $\alpha>0$.
\begin{enumerate}
\item The weighted shift $V_\alpha$ of Theorem~\ref{thm:discrete} is unitarily equivalent to the cogenerator
of a contraction
semigroup whose generator satisfies \eqref{eq:RLB} with the optimal constant $c_\alpha$, namely of the
semigroup of Theorem~\ref{thm:hom}.
\item For $0<c<1$ let $\chi(c)$ be the largest number such that the cogenerator of every contraction
semigroup satisfying \eqref{eq:RLB} with constant $c$ satisfies \eqref{eq:RLBd} with constant $\chi(c)$.
Then
\[
\frac{c}{2+2c}\ \le\ \chi(c)\ \le\ \frac{c}{1+\sqrt{1-c^2}} ,
\]
so $\chi(c)\sim c/2$ as $c\to0$.
\end{enumerate}
\end{corollary}

\begin{proof}
(i) is Theorem~\ref{thm:cogen-hom}. (ii) The lower bound is Proposition~\ref{prop:cogen}. Let $\alpha'>0$
with $c_{\alpha'}=c$, so that $1+\alpha'=(1+\sqrt{1-c^2})^2/c^2$. By (i) and Theorem~\ref{thm:discrete}, $V_{\alpha'}$ is
unitarily equivalent to the cogenerator of a contraction semigroup satisfying \eqref{eq:RLB} with constant $c$, and its optimal
constant in \eqref{eq:RLBd} is $(1+\alpha')^{-1/2}=c/(1+\sqrt{1-c^2})$.
\end{proof}

Thus the discrete example of Section~\ref{sec:discrete} is the cogenerator of the homogeneous continuous
example, and Proposition~\ref{prop:cogen} deduces \eqref{eq:RLBd} for it from \eqref{eq:RLB}, with a
constant which is off by a factor tending to $1$ as $\alpha\to\infty$.

\subsection*{Acknowledgments}
We thank F.~Zampaglione for informing us, after the first version of this paper appeared, of his note
\cite{Zamp}, which contains the case $\alpha=2$ of Theorem~\ref{thm:main}.
R.~\v{S}krekovski acknowledges partial support from the Slovenian Research and Innovation Agency
program P1-0383. Daniel Velinov acknowledges the partial support by the Ministry of Education and Science, project ``Integral Transformations in Applications: New Approaches of Modeling Dynamical Systems''.

\subsection*{Declaration on the use of AI}
The authors used OpenAI Codex and Anthropic Claude throughout the preparation of this paper, including in developing of some of the proofs. The authors have reviewed and edited the content as needed and take full responsibility for the content of the publication.


\begin{thebibliography}{99}
\bibitem{BGT} N.\,H. Bingham, C.\,M. Goldie and J.\,L. Teugels,
\emph{Regular Variation},
Cambridge Univ. Press, Cambridge, 1987.

\bibitem{BG} C.\,J.\,K. Batty and F. Geyer,
\emph{Lower Bounds for Unbounded Operators and Semigroups},
J. Operator Theory 78 (2017), 473--500.

\bibitem{vC1} J.\,A. van Casteren,
\emph{Operators Similar to Unitary or Selfadjoint Ones},
Pacific J. Math. 104 (1983), 241--255.

\bibitem{vC2} J.\,A. van Casteren,
\emph{Boundedness Properties of Resolvents and Semigroups of Operators},
in: Linear Operators, Banach Center Publ. 38, Warsaw, 1997, 59--74.

\bibitem{EN} K.-J. Engel and R. Nagel,
\emph{One-Parameter Semigroups for Linear Evolution Equations},
Grad. Texts in Math. 194, Springer, New York, 2000.

\bibitem{Gomilko} A.\,M. Gomilko,
\emph{Conditions on the Generator of a Uniformly Bounded $C_0$-Semigroup},
Funct. Anal. Appl. 33 (1999), 294--296,
doi:10.1007/BF02467113.

\bibitem{JZ} B. Jacob and H. Zwart,
\emph{Counterexamples Concerning Observation Operators for $C_0$-Semigroups},
SIAM J. Control Optim. 43 (2004), 137--153.

\bibitem{OPSO} K.\,R. Madou, I. Remizov and R. Vafadar (eds.),
\emph{Open Problems in One-Parameter Operator Semigroups Theory},
arXiv:2410.00416v2 (2024).

\bibitem{MSV1} Z. Misajleski, R. \v{S}krekovski and D. Velinov,
\emph{Uniform Lower Bounds for Resolvents Do Not Imply Uniform Lower Bounds for Contraction Semigroups},
arXiv:2612.01386v1 (2026).

\bibitem{Muck} B. Muckenhoupt,
\emph{Hardy's Inequality with Weights},
Studia Math. 44 (1972), 31--38.

\bibitem{OMT} J. Oliva-Maza and Yu. Tomilov,
\emph{Similarity to Contraction Semigroups: Structural Properties, Criteria, and Applications to Control Theory},
arXiv:2509.01007 (2025).

\bibitem{ShiFeng} D.-H. Shi and D.-X. Feng,
\emph{Characteristic Conditions of the Generation of $C_0$-Semigroups in a Hilbert Space},
J. Math. Anal. Appl. 247 (2000), 356--376,
doi:10.1006/jmaa.2000.6810.

\bibitem{SzN} B. Sz.-Nagy,
\emph{On Uniformly Bounded Linear Transformations in Hilbert Space},
Acta Sci. Math. (Szeged) 11 (1947), 152--157.

\bibitem{SzNF} B. Sz.-Nagy, C. Foias, H. Bercovici and L. K\'erchy,
\emph{Harmonic Analysis of Operators on Hilbert Space},
2nd ed., Universitext, Springer, New York, 2010.

\bibitem{Szego} G. Szeg\H{o},
\emph{Orthogonal Polynomials},
4th ed., Amer. Math. Soc. Colloq. Publ. 23, Amer. Math. Soc., Providence, RI, 1975.

\bibitem{vN} J. van Neerven,
\emph{The Asymptotic Behaviour of Semigroups of Linear Operators},
Oper. Theory Adv. Appl. 88, Birkh\"auser, Basel, 1996.

\bibitem{Zamp} F. Zampaglione,
\emph{A Contraction Weighted-Shift Counterexample for Lower Bounds of Semigroup Orbits (OPSO Problem 26)},
preprint, Zenodo, 2026,
doi:10.5281/zenodo.21940714.

\bibitem{Zwart2001} H. Zwart,
\emph{On the Invertibility and Bounded Extension of $C_0$-Semigroups},
Semigroup Forum 63 (2001), 153--160.

\bibitem{Zwart2013} H. Zwart,
\emph{Left-Invertible Semigroups on Hilbert Spaces},
J. Evol. Equ. 13 (2013), 335--342.
\end{thebibliography}
\end{document}